\documentclass[12pt]{article}

\usepackage{mathrsfs,stackengine}
\usepackage{amsmath,amsfonts,amssymb,amsthm,mathtools} 
\usepackage{icomma} 
\usepackage{graphicx}
\usepackage{authblk}

\newcommand{\ar}{\vartriangleright}

\newtheorem{theorem}{Theorem}
\newtheorem{lemma}[theorem]{Lemma}

\newtheorem{corollary}[theorem]{Corollary}
\newtheorem{proposition}[theorem]{Proposition}

\newtheorem{definition}[theorem]{Definition}
\newtheorem{example}[theorem]{Example}
\newtheorem{remark}[theorem]{Remark}

\newcommand{\bl}{\begin{lemma}}
\newcommand{\el}{\end{lemma}}
\newcommand{\bt}{\begin{theorem}}
\newcommand{\et}{\end{theorem}}
\newcommand{\bcor}{\begin{corollary}}
\newcommand{\ecor}{\end{corollary}}
\newcommand{\bp}{\begin{proof} \ }
\newcommand{\ep}{\end{proof} \medskip}
\newcommand{\bpr}{\begin{proposition}}
\newcommand{\epr}{\end{proposition}}
\newcommand{\brem}{\begin{remark} \em}
\newcommand{\erem}{\end{remark}}
\newcommand{\bd}{\begin{definition} \em}
\newcommand{\ed}{\end{definition}}
\newcommand{\bex}{\begin{example} \em
}
\newcommand{\eex}{\end{example}}
\newcommand{\beq}{\begin{equation} }
\newcommand{\eeq}{\end{equation}}

\newcommand{\bi}{\begin{itemize}
  }
\newcommand{\ei}{\end{itemize}}
\newcommand{\ben}{\begin{enumerate} }
\newcommand{\een}{\end{enumerate} }

\newenvironment{enumr}{

\begin{enumerate}     }{\end{enumerate}

}

\newcommand{\benr}{\begin{enumr}
  }
\newcommand{\eenr}{
\end{enumr}}

\newcommand{\ignore}[1]{}

\newcommand{\al}[1]{\forall #1\:}
\newcommand{\ex}[1]{\exists #1\:}

\newlength{\hilflh}

\newcommand{\naturals}{\mathbb{N}}

\newcommand{\cT}{{\mathcal T}}
\newcommand{\cP}{{\mathcal P}}

\newcommand{\cW}{{\mathcal W}}

\newcommand{\cU}{{\mathcal U}}

\newcommand{\gd}{\delta}

\renewcommand{\phi}{\varphi}

\newcommand{\imp}{\rightarrow}
\newcommand{\eqv}{\leftrightarrow}

\newcommand{\ol}{\overline}

\newcommand{\K}{\mathsf{K}}

\newcommand{\la}{\langle}
\newcommand{\ra}{\rangle}

\newcommand{\Imp}{\Rightarrow}

\newcommand{\Var}{\mathrm{Var}}

\renewcommand{\leq}{\leqslant}
\renewcommand{\geq}{\geqslant}

\newcommand{\Fm}{\mathrm{Fm}}

\usepackage{tikz-cd}
\usetikzlibrary{arrows,arrows.meta}
\tikzcdset{arrow style=tikz, diagrams={>=stealth'}}

\renewcommand{\phi}{\varphi}

\usepackage{enumerate}
\usepackage{enumitem}
\usepackage{ytableau}

\renewcommand{\l}{\langle}

\renewcommand{\j}{\j_2}
\newcommand{\with}{\, \& \,}

\renewcommand{\j}{\mathrm{J}}

\usepackage{mathtools}
\usepackage{subcaption}
\usepackage[e]{esvect}

\newcommand\ad[1][]{\def\stacktype{L}%
    \mathrel{{\mid}\mkern-3.5mu{\sim}\stackunder[.9\dp\strutbox]{}{$\!\scriptstyle#1$}}}
\providecommand{\keywords}[1]
{ \medskip
  \small \noindent	
  \textbf{{Key words:}} #1
}

\makeatletter
\newcommand{\dotop}[1]{{\mathpalette\dotop@{#1}}}
\newcommand{\dotop@}[2]{%
  \vphantom{#2}%
  \ooalign{$\m@th#1\mathop#2$\cr\hidewidth$\m@th#1\cdot$\hidewidth\cr}%
}
\makeatother
\newcommand{\dia}{{\mathop\lozenge}}

\newcommand{\bxd}{\dotop{\square}}

\newcommand{\bx}{\square}

\usepackage{url}
\usepackage{hyperref}
\hypersetup{hidelinks}
\usepackage[margin=2.5cm]{geometry}
\usepackage{bussproofs}
\usepackage{multicol}

\title{Unification and Admissible Rules\\ in Modal Logics $\K+\bx^n \bot$}
\author{Nikita V. Lukashov\\
{lnv619@gmail.com}}
\affil{(submitted to \emph{JLC})}
\date{\today}

\begin{document}
\maketitle
\begin{abstract}
This paper adapts Ghilardi's (2000) method of projective
formulas to study unification and admissibility in the modal
logics $\K_n:=\K+\bx^n\bot$ (the logics of irreflexive
trees of height at most $n$).
Central to our approach is a semantic characterization of
$\K_n$-projective formulas, which provides a uniform
framework for studying unification and admissibility
in these generally non-transitive logics.
We give a simpler and conceptually more transparent proof
that $\K_n$ has finitary unification type for every
$n\geq 2$, a result previously established by
Balbiani et al.\ (2023), and show that finite projective
approximations can be effectively constructed.
Building on these results, we adapt Je\v{r}\'abek's (2005)
approach to obtain explicit bases of generalized
$\K_n$-admissible rules and show that $\K_n$ is the only
quasi-normal modal logic admitting all such rules.
We also determine the exact computational complexity
of the problems under consideration.
For every fixed $n\geq 2$, satisfiability and unification
in $\K_n$ are $\mathrm{NP}$-complete, while deciding
$\K_n$-projectivity is $\Pi^p_2$-complete.
Ordinary and generalized $\K_n$-admissibility are both
$\mathrm{coNEXP}$-complete for $n\geq 3$ and belong to
$\mathrm{coNE}$, whereas for $n=2$ both problems are
$\Pi^p_3$-complete by earlier results of Je\v{r}\'abek
(2007).
Finally, we establish the $\mathrm{NP}$-completeness
of elementary unification for any consistent normal
modal logic having only finitely many ground formulas
up to provable equivalence, thereby answering a question
of Balbiani et al.\ (2023) concerning the complexity of
elementary unification in locally tabular modal logics.

\end{abstract}

\section{Introduction}

The \emph{unification problem} for a logic $L$ asks whether
a given formula $\phi$ has an $L$-unifier, that is, whether
there exists a substitution $\sigma$ such that $\sigma(\phi)$
is a theorem of $L$.
When $\phi$ is unifiable in $L$, a natural further question
concerns the structure of the set of all its $L$-unifiers.
Unification theory formalizes this question by assigning
to $L$ a \emph{unification type}.
Beyond its own significance, unification provides a natural
route to the study of admissibility, as we shall demonstrate
in this paper.

The systematic study of unification in propositional logics
was pioneered by Silvio Ghilardi in the 1990s
(see \cite{ghilardi1999unification, ghilardi2000best}).
By introducing the notions of projective formulas and
projective substitutions, he established that in many
modal and intermediate logics, including $\mathsf{Int}$,
$\mathsf{K4}$, $\mathsf{S4}$, and $\mathsf{GL}$,
a finite complete set of unifiers of any unifiable
formula can be effectively constructed.
His work yielded simple and uniform proofs of Rybakov's
earlier decidability results on the admissibility of rules
\cite{rybakov1984criterion, rybakov1997admissibility}.
Moreover, Ghilardi's framework became instrumental
in obtaining explicit bases of admissible rules,
as demonstrated by Iemhoff \cite{iemhoff2001admissible}
for intuitionistic logic and Je\v{r}\'abek
\cite{jevrabek2005admissible} for modal logics.

The unification type of a modal logic is highly sensitive
to even minor changes in its axiomatic basis.
For instance, L.\,D.~Beklemishev
\cite{beklemishev2024unification} showed that the polymodal
provability logic $\mathsf{GLP}$, even with just two
modalities, has nullary unification type.
By contrast, the present author
\cite{lukashov2025unification} proved that the subsystems
$\mathsf{J}_t$ of $\mathsf{GLP}$ with $t$ modalities
(to which $\mathsf{GLP}$ can be reduced in the sense
of \cite{beklemishev2010kripke}) have finitary
unification type.

In this paper, we study unification and admissibility in
the modal logics $\K_n:=\K+\bx^n\bot$, which are the logics
of irreflexive trees of height at most $n$.
Our approach is based on a semantic characterization
of $\K_n$-projective formulas and provides a uniform
framework for studying both problems in these generally
non-transitive logics.
Our main contributions are a new proof of finitary
unification, the construction of projective approximations,
an explicit axiomatization of generalized
$\K_n$-admissible rules, a characterization of $\K_n$
in terms of its admissible rules, and a classification
of the computational complexity of the corresponding
decision problems.

As far as unification is concerned, the case $n=1$
is straightforward.
Every formula is equivalent in $\K_1$ to a formula
without modalities, so $\K_1$ inherits unitary
unification type from classical propositional logic
$\mathsf{CL}$, in which every unifiable formula
is projective (see, e.g., \cite{balbiani2019gentle}).
The first non-trivial case, $n=2$, was treated by
P.~Balbiani et al.~\cite{balbiani2022unification},
who established the finitary unification type of
$\K_2$ using a series of combinatorial lemmas.
They subsequently extended their method to arbitrary
$n\geq 2$, showing that unification in $\K_n$ is finitary
and not filtering \cite{balbiani2023remarks}.
Our approach provides a conceptually simpler proof
based on projective formulas rather than on a series
of combinatorial lemmas.
More importantly, it yields the tools needed for
a subsequent investigation of admissibility.

For every $n\in\naturals$, the logic $\K_n$ is locally
tabular; that is, over any finite set of propositional
variables, there are only finitely many formulas up
to provable equivalence.
In 2022, W.~Dzik et al.~\cite{dzik2022finitary}
established a semantic criterion for the existence
of finite complete sets of unifiers in locally tabular
normal modal logics, without assuming transitivity.
Their criterion is formulated in terms of maps between
Kripke models satisfying conditions closely related
to bisimulation.
Using this criterion, they determined the unification
types of several logics defined by finite frames,
demonstrating, in particular, that even tabular
modal logics may have nullary unification type.

In the context of logics of bounded height, we should
also mention Ghilardi's investigation of unification
in intermediate logics of finite depth
\cite{ghilardi2004unification}.
Using category-theoretic methods based on finitely
presented projective objects
(see \cite{ghilardi1997unification}) and duality,
he obtained both positive and negative results
concerning finitary unification in locally finite
varieties of Heyting algebras.
In particular, while adding a bounded-height axiom
preserves the existence of finite complete sets of
unifiers, imposing an additional restriction on
width may destroy this property.

Rather than relying on the general criterion of
\cite{dzik2022finitary}, we adapt Ghilardi's framework
of projective formulas from \cite{ghilardi2000best}.
There are two principal obstacles to applying
Ghilardi's results directly to the logics $\K_n$:
\benr
    \item the logics $\K_n$ are not transitive for $n\geq 3$;
    \item the class of $\K_n$-frames does not satisfy
    the extension condition.
\eenr

In Section~\ref{sec4:proj-and-extension}, we overcome
the first difficulty by modifying Ghilardi's basic
substitution $\theta^A_\phi$.
We establish that a formula $\phi$ is $\K_n$-projective
iff the class of $n$-trees satisfying $\phi$ has the
$\K_n$-extension property
(Theorem~\ref{theorem1: projectivity and ext}).
Although the lack of transitivity requires particular
care in dealing with generated submodels, the boundedness
of height considerably simplifies the construction:
provided that the extension property holds, at most
$n$ applications of the composition of all basic
substitutions suffice to obtain a projective unifier.
This allows us to avoid Ghilardi's more involved
arguments concerning minimal ranks and bisimulation
equivalence classes.

The second difficulty is addressed in
Section~\ref{sec5:finit-unif-in-Kn}.
Although the class of $\K_n$-frames is not closed
under arbitrary sums, the stabilization of bisimulation
approximations allows us to establish the necessary
closure and extension properties
(Propositions~\ref{prop1: <_k-closure}--%
\ref{prop2: extM -> extM_n}).
Furthermore, every formula is equivalent in $\K_n$
to one of modal depth at most $n-1$
(Proposition~\ref{prop4}).
Combining these observations with our characterization
of projective formulas, we establish the finitary
unification type of $\K_n$ for every $n\geq 2$
(Theorem~\ref{th:finitary-unification-in-Kn}).

The proof also leads naturally to the notion of a
$\K_n$-projective approximation.
We show that a finite $\K_n$-projective approximation
can be effectively constructed for every formula
(Theorem~\ref{th:n-approxim}).
This yields decision procedures for unification
and admissibility and, crucially, reduces the study
of admissible rules to that of derivability from
projective formulas.

Building on these results, in Section~\ref{sec7:bases}
we adapt Je\v{r}\'abek's framework
\cite{jevrabek2005admissible} to establish that the
sequents
\begin{equation} \label{eq:bases_n}
    \bx\phi\imp\bigvee_{i<k}\bx\psi_i
    \ar
    \{\phi\land\bx^{n-1}\bot\imp\psi_i\mid i<k\}
    \tag{$\star_n$}
\end{equation}
form a basis of generalized $\K_n$-admissible rules.

To this end, we introduce an auxiliary modal logic
$\K_n^\bx$ and a corresponding Gentzen calculus,
establishing their equivalence with derivability
in the $\mathrm{AR}$-system axiomatized by
\eqref{eq:bases_n}
(Proposition~\ref{prop:boxed-logic}).
We then establish the soundness and completeness of
$\K_n^\bx$ w.r.t.\ root validity in the class of
$n$-extensible irreflexive $(n+1)$-frames
(Theorem~\ref{th:comleteness-for-box}).
The notion of $n$-extensibility is based on
Je\v{r}\'abek's notion of a tight predecessor
(see Definition~\ref{def:tight-pred}),
adapted to bounded-height frames.
Combining this completeness result with our
characterization of projective formulas, we obtain
the desired axiomatization
(Theorem~\ref{th:adm-char}).

We also establish a maximality property analogous to
that proved by Je\v{r}\'abek for $\mathsf{GL}$:
every quasi-normal modal logic $L$ in which all
instances of \eqref{eq:bases_n} are admissible
is contained in $\K_n$ (Theorem~\ref{th:maximality}).
Consequently, $\K_n$ is the only quasi-normal modal
logic admitting all generalized $\K_n$-admissible rules (Corollary \ref{cor:admiss-rules-single}).

The computational complexity of admissibility was
systematically investigated by Je\v{r}\'abek in
\cite{jerabek2007complexity}, where he established
$\mathrm{coNEXP}$-completeness and the sharper upper
bound $\mathrm{coNE}$ for a broad class of modal and
intermediate logics, including $\mathsf{GL}$,
$\mathsf{S4}$, and $\mathsf{Int}$.
Of particular relevance to our investigation are his
results on the bounded-height logics
$\mathsf{GL}+\bx^n\bot$:
their admissibility problem belongs to
$\mathrm{coNE}$
\cite{jevrabek2005admissible}
and is $\Pi^p_3$-complete for $n=2$ and
$\mathrm{coNEXP}$-complete for $n\geq 3$
\cite{jerabek2007complexity}.
Since $\K_2=\mathsf{GL}+\bx^2\bot$, his results
directly apply to $\K_2$, whereas for $n\geq 3$,
the lack of transitivity requires a different argument.

In Section~\ref{sec:complex-res}, we determine the
exact computational complexity of $\K_n$-satisfiability,
projectivity, unification, and admissibility
(Theorems~\ref{th:NP-sat-prob},
\ref{prop:proj-PSPACE},
\ref{th:admissibility-complexity-complete},
and Corollary~\ref{cor:complexity-of-unification}).
Our results, together with the elementary case
$n=1$ and Je\v{r}\'abek's results for $n=2$,
are summarized in Table~\ref{tab:complexity-summary}.

\begin{table}[htbp]
\centering
\renewcommand{\arraystretch}{1.3}
\begin{tabular}{lccc}
\hline
Problem & $n=1$ & $n=2$ & $n\geq 3$ \\
\hline
Satisfiability
    & $\mathrm{NP}$
    & $\mathrm{NP}$
    & $\mathrm{NP}$ \\
Projectivity
    & $\mathrm{NP}$
    & $\Pi^p_2$
    & $\Pi^p_2$ \\
Unification
    & $\mathrm{NP}$
    & $\mathrm{NP}$
    & $\mathrm{NP}$ \\
Ordinary admissibility
    & $\mathrm{coNP}$
    & $\Pi^p_3$
    & $\mathrm{coNEXP}$ \\
Generalized admissibility
    & $\mathrm{coNP}$
    & $\Pi^p_3$
    & $\mathrm{coNEXP}$ \\
\hline
\end{tabular}
\caption{Complexity of decision problems for $\K_n$
with $n$ fixed. All entries denote completeness
under polynomial-time reductions.}
\label{tab:complexity-summary}
\end{table}

Moreover, we show that ordinary and generalized
$\K_n$-admissibility belong to $\mathrm{coNE}$.
Our upper bound is obtained from the constructions
employed in the completeness proof for $\K_n^\bx$,
whereas the lower bound for $n\geq 3$ is established
by adapting Je\v{r}\'abek's argument
\cite{jerabek2007complexity} using dependency
quantified Boolean formulas.
Thus, our complexity results for satisfiability and
admissibility agree with those previously obtained
by Je\v{r}\'abek for the logics $\mathsf{GL}+\bx^n\bot$.
In particular, the absence of transitivity does not
affect the complexity classification of these problems.

As for unification, we establish a more general result
(Theorem~\ref{th:general-complexity-of-unification}):
the elementary unification problem for any consistent
normal modal logic having only finitely many ground
formulas up to provable equivalence is
$\mathrm{NP}$-complete.
This result applies equally to the logics $\K_n$
and $\mathsf{GL}+\bx^n\bot$.
More generally, it settles the question of the
complexity of elementary unification in locally
tabular normal modal logics raised by Balbiani et al.\
\cite{balbiani2023remarks}, regardless of their
unification type or whether the logics themselves
are decidable.

The paper concludes with a discussion of the relationship
between unification and admissibility in $\K$ and in
the logics $\K_n$, together with several directions
for further research
(Section~\ref{sec9:future reseorch}).
\section{Preliminaries} \label{sec2:priliminaries}

The \textit{modal language} consists of propositional variables
$\Var=\{p_1, p_2, \ldots\}$, the constants $\top$ and $\bot$,
the usual propositional connectives, and the unary modal
connective $\bx$.
For a finite list of variables $\ol{p}=(p_1, \ldots, p_n)$,
we denote by $\Fm(\ol{p})$ the set of all modal formulas
whose variables belong to $\ol{p}$.

The \textit{modal depth} of a formula $\phi$ is the maximum
number of nested modal operators in $\phi$, i.e.\
$d(p_i)=d(\top)=d(\bot)=0$, $d(\neg\phi)=d(\phi)$,
$d(\phi\circ\psi)=\max\{d(\phi), d(\psi)\}$, where $\circ$
is a binary propositional connective, and
$d(\bx\phi)=1+d(\phi)$.
We also introduce the abbreviations
$\dia\phi:=\neg\bx\neg\phi$, $\bx^0\phi:=\phi$,
$\bx^n\phi:=\bx\cdots\bx\phi$ ($n$ times), and
$\bx^{<n}\phi:=\bx^0\phi\land\bx^1\phi\land\ldots
\land\bx^{n-1}\phi$ (for $n\geq 1$).
For a finite set of formulas $\Gamma$, we put, as usual,
$\bx\Gamma:=\{\bx\varphi\mid\varphi\in\Gamma\}$,
$\bigwedge\Gamma:=\bigwedge_{\varphi\in\Gamma}\varphi$,
and $\bigvee\Gamma:=\bigvee_{\varphi\in\Gamma}\varphi$,
where $\bigwedge\varnothing=\top$ and
$\bigvee\varnothing=\bot$.

A \textit{normal modal logic} is a set of modal formulas
that contains all propositional tautologies and the
normality axiom
$\bx p\to(\bx(p\to q)\to\bx q)$ and is closed under
the rules of substitution (Sub), modus ponens (MP),
and necessitation (Nec).
The minimal normal modal logic is denoted by $\K$.
We write $\K+\phi$ for the least normal modal logic
containing $\phi$.

If $L$ is a normal modal logic, we write $\vdash_L\phi$
(or, occasionally, $L\vdash\phi$) for $\phi\in L$.
More generally, for a set of formulas $\Gamma$,
$\Gamma\vdash_L\phi$ means that $\phi$ is derivable
from $\Gamma$ using the formulas of $L$ and the rules
(MP) and (Nec).
Substitution is not allowed on formulas from $\Gamma$.
In particular, $\phi\vdash_L\bx\phi$; thus, our notation
$\vdash_L$ refers to the global rather than the local
consequence relation.

A \textit{Kripke frame} for the modal language is a pair
$\la W, R\ra$, where $R$ is a binary relation on a
non-empty set $W$.
A \textit{Kripke model over a list of variables $\ol{p}$}
is a tuple $\la\ol{p}, W, R, v\ra$, where $\la W, R\ra$
is a Kripke frame and $v:\ol{p}\to\cP(W)$ is a
\textit{valuation}, assigning to each variable $p_i$
from $\ol{p}$ the set of nodes at which it is satisfied.
We extend the valuation $v$ to the \textit{satisfaction
relation} $\Vdash$ between nodes of $\cW$ and formulas
from $\Fm(\ol{p})$ in the usual way for propositional
connectives and by setting
\[
\cW, x \Vdash \bx\psi
\quad\text{iff}\quad
\forall y\in W\ (xRy\Rightarrow\cW, y \Vdash\psi).
\]
A formula $\phi\in\Fm(\ol{p})$ is \textit{satisfied}
in a Kripke model $\cW$ over $\ol{p}$
(denoted by $\cW\vDash\phi$) iff
$\cW, x \Vdash\phi$ for every $x\in W$.
Throughout the paper, we write $x\in\cW$ for $x\in W$.
We also omit the list of variables $\ol{p}$ whenever
it is clear from the context.

The \textit{generated submodel $\cW_x$} of $\cW$
is the restriction of $\cW$ to the least subset
$W_x\subseteq W$ containing $x$ and closed under
$R$-successors, i.e.\ such that
$(y\in W_x\with yRz)$ implies $z\in W_x$.
The node $x$ is called the \textit{root} of $\cW_x$.
We denote by $\la\ol{p}, W, R, r, v\ra$ a rooted
Kripke model $\cW=\la\ol{p}, W, R, v\ra$ with root $r$.

If a Kripke frame $\la W, R\ra$ is finite and has no
$R$-cycles (i.e.\ sequences of nodes of the form
$x_1Rx_2R\ldots Rx_kRx_1$), the \textit{height} of
a node $x\in W$ is defined inductively by
\[
h(x)=1+\sup\{h(y)\mid xRy\},
\]
where $\sup\varnothing=0$.
In particular, every leaf has height $1$, and for
every positive integer $k$ we have $h(x)=k$ iff
$x\Vdash\bx^k\bot\land\dia^{k-1}\top$.

By a \textit{tree} we mean a directed graph with a
distinguished node $r$, called the root, such that $r$
has no predecessors, every other node has exactly
one immediate predecessor, and every node is reachable
from $r$ along a directed path. The following theorem is an easy consequence of
the standard completeness theorem for $\K$ w.r.t.\
finite irreflexive trees
(see \cite{blackburn2001modal, chagrov1997modal})
and the preceding observation.

\bt \label{th1:compteness-theorem}
For every positive integer $n$, the logic
$\K_n:=\K+\bx^n\bot$ is sound and complete w.r.t.\
the class of all finite irreflexive tree-like
Kripke models of height at most $n$.
\et

For brevity, we refer to such models as \textit{$n$-trees}.
We denote by $\mathrm{MOD}^n_{\ol{p}}$ the class of all
$n$-trees over $\ol{p}$, and by
$\mathrm{MOD}^n_{\ol{p}}(\phi)$ the class of all
$n$-trees over $\ol{p}$ in which
$\phi\in\Fm(\ol{p})$ is satisfied.
In our terminology, $m$-trees are fine $n$-trees, for $m\leq n$.
We collect some useful properties of the logics
$\K_n$ in the following lemma.

\bl \label{lem:modal properties-for-K}
Let $\Gamma$ be a finite set of formulas and $\phi$
a formula.
For every positive integer $n$, the following hold:
\benr
    \item $\Gamma\vdash_{\K_n}\phi$ iff
    $\K_n\vdash\bx^{<n}(\bigwedge\Gamma)\imp\phi$;
    \item $\K_{n+1}\vdash\bx\phi$ iff
    $\K_n\vdash\phi$.
\eenr
\el

\bp
(i) Put $\alpha:=\bx^{<n}(\bigwedge\Gamma)$.
Since $\K_n\vdash\bx^n\bot$, we have
$\K_n\vdash\alpha\imp\bx\alpha$.
Thus, by induction on the derivation of $\phi$ from
$\Gamma$, we obtain $\K_n\vdash\alpha\imp\phi$.
Conversely, $\Gamma\vdash_{\K_n}\alpha$ follows by
successive applications of (Nec) and propositional
reasoning, whence $\Gamma\vdash_{\K_n}\phi$.

(ii) By Theorem~\ref{th1:compteness-theorem},
it suffices to observe that every submodel generated
by an immediate successor of the root of an
$(n+1)$-tree is an $n$-tree.
Conversely, every $n$-tree can be obtained in this
way by adding a new root.
\ep

An immediate consequence of the preceding lemma
is the following generalization of the completeness
theorem for $\K_n$, which will be helpful in our
subsequent constructions.

\bt \label{th:strong-completeness}
Let $\phi$ and $\psi$ be formulas over $\ol{p}$,
and let $n\geq 1$.
Then the following conditions are equivalent:
\benr
    \item $\mathrm{MOD}^n_{\ol{p}}(\psi)
    \subseteq\mathrm{MOD}^n_{\ol{p}}(\phi)$;
    \item $\psi\vdash_{\K_n}\phi$.
\eenr
\et

We shall also use the standard notion of
$k$-bisimilarity (see \cite{blackburn2001modal,
goranko20075}).
For each $k\geq 0$, we define the relation $\sim_k$
of $k$-bisimilarity between rooted Kripke models
over $\ol{p}$ by induction on $k$:
\begin{itemize}
    \item $\cW_x\sim_0\cW'_{x'}$ iff $x$ and $x'$
    satisfy the same propositional variables
    ($\cW, x \Vdash p$ iff $\cW', x' \Vdash p$,
    for every $p\in\ol{p}$).

    \item $\cW_x\sim_{k+1}\cW'_{x'}$ iff
    \benr
        \item $\cW_x\sim_0\cW'_{x'}$;
        \item $\forall y\in\cW_x\
        (xRy\Rightarrow\exists y'\in\cW'_{x'}\
        (x'R'y'\with\cW_y\sim_k\cW'_{y'}))$;
        \item $\forall y'\in\cW'_{x'}\
        (x'R'y'\Rightarrow\exists y\in\cW_x\
        (xRy\with\cW_y\sim_k\cW'_{y'}))$.
    \eenr
\end{itemize}
Clearly, $\sim_k$ is an equivalence relation
for every $k\geq 0$.
The following two propositions summarize some
well-known properties of $k$-bisimilarity.

\bpr[{cf.\ \cite[Section 3.2]{goranko20075}}]
\label{prop_char_form}
For any rooted Kripke model $\cW_x$ over $\ol{p}$
and any $k\geq 0$, there exists a formula
$X^k_{\cW_x}\in\Fm(\ol{p})$ of modal depth at most
$k$ such that
\begin{equation}\label{proposition_closure}
    \cW'_{x'}, x' \Vdash X^k_{\cW_x}
    \quad\text{iff}\quad
    \cW_x\sim_k\cW'_{x'}
    \tag{$\sim_k$}
\end{equation}
holds for every rooted Kripke model
$\cW'_{x'}$ over $\ol{p}$.
\epr

\bpr \label{bissimulation}
Let $\cW_x$ and $\cW'_{x'}$ be two rooted Kripke
models over $\ol{p}$, and let $k\geq 0$.
Then the following conditions are equivalent:
\benr
    \item $\cW_x\sim_k\cW'_{x'}$;
    \item for every formula $\phi\in\Fm(\ol{p})$
    with $d(\phi)\leq k$,
    \[
    \cW_x, x \Vdash\phi
    \quad\text{iff}\quad
    \cW'_{x'}, x' \Vdash\phi.
    \]
\eenr
\epr

\bp
(i)$\Imp$(ii) follows by a straightforward induction
on the construction of $\phi$.
For the converse implication, we use the characteristic
formulas from Proposition~\ref{prop_char_form}.
\ep

Finally, we point out a useful property of bisimulation
on $n$-trees: on trees of bounded height, the hierarchy
of approximations to bisimulation stabilizes.
We will repeatedly use this observation in what follows.

\brem \label{rem2: bisimulation for trees}
A straightforward induction on $n$ shows that
if two $n$-trees are $(n-1)$-bisimilar, then they
are $m$-bisimilar for every $m\geq n$.
\erem
\section{Substitutions and projective formulas}
\label{sec3:sub-and-proj}

A \textit{substitution} is a homomorphism of formula algebras
$\sigma:\Fm(\ol{p})\to\Fm(\ol{q})$, where $\ol{p}$ and $\ol{q}$
are finite lists of variables.
The \textit{composition} of the substitutions
$\sigma:\Fm(\ol{p})\to\Fm(\ol{q})$ and
$\tau:\Fm(\ol{q})\to\Fm(\ol{r})$ is the substitution
$\tau\sigma:\Fm(\ol{p})\to\Fm(\ol{r})$ defined by
$(\tau\sigma)(p)=\tau(\sigma(p))$ for all $p\in\ol{p}$.

Let $L$ be a normal modal logic.
A substitution $\sigma_1:\Fm(\ol{p})\to\Fm(\ol{q})$
is \textit{less general in $L$} than a substitution
$\sigma_2:\Fm(\ol{p})\to\Fm(\ol{r})$
(denoted by $\sigma_1\leqslant\sigma_2$) iff there exists
a substitution $\tau:\Fm(\ol{r})\to\Fm(\ol{q})$ such that
\[
L\vdash\tau(\sigma_2(p))\leftrightarrow\sigma_1(p)
\]
for all $p\in\ol{p}$.
Notice that $\leq$ is a preorder (i.e.\ a reflexive and
transitive relation) on substitutions.

A substitution $\sigma:\Fm(\ol{p})\to\Fm(\ol{q})$
is called an \textit{$L$-unifier} of a formula
$\phi\in\Fm(\ol{p})$ iff $L\vdash\sigma(\phi)$.
Let $U_L(\phi)$ denote the set of all $L$-unifiers
of $\phi$.
A subset $S\subseteq U_L(\phi)$ is called \textit{complete}
if every $L$-unifier of $\phi$ is less general in $L$
than some member of $S$.
An $L$-unifier $\sigma$ of $\phi$ is called a
\textit{most general unifier} (\textit{mgu} for short)
of $\phi$ iff $\{\sigma\}$ is a complete set of
$L$-unifiers of $\phi$.

We recall the notion of the \textit{type} of a preordered
set.
A \textit{$\mu$-set} of a preordered set $\la P, \leq\ra$
is a subset $M\subseteq P$ satisfying the following
conditions:
\benr
    \item every $x\in P$ is less than or equal to some
    $m\in M$;
    \item any two distinct elements of $M$ are
    $\leq$-incomparable.
\eenr
If $\la P, \leq\ra$ has no $\mu$-set, it is said to have
type $0$ (\textit{nullary}).
Otherwise, all its $\mu$-sets have the same cardinality
(see, e.g., \cite{ghilardi1997unification}), and
$\la P, \leq\ra$ is said to have type $1$, $\omega$,
or $\infty$ (\textit{unitary}, \textit{finitary}, or
\textit{infinitary}, respectively) according to whether
it has a $\mu$-set of cardinality $1$, of finite
cardinality greater than $1$, or of infinite cardinality.
The \textit{unification type} of a logic $L$ is then
defined as the maximum of the types of
$\la U_L(\phi), \leq\ra$ over all $L$-unifiable formulas
$\phi$, where the types are ordered as
$1<\omega<\infty<0$.

For our purposes, the following equivalent characterization
of finitary unification type will be particularly useful.

\brem
A logic $L$ has finitary unification type iff every
$L$-unifiable formula has a finite complete set of
$L$-unifiers, and there exists an $L$-unifiable formula
with no most general unifier.
\erem

We now turn to the semantics of substitutions, which
will play a central role in our study of projective formulas.

Given a substitution $\sigma:\Fm(\ol{p})\to\Fm(\ol{q})$,
we associate with a Kripke model
$\cW=\la\ol{q}, W, R, v\ra$ over $\ol{q}$ a Kripke model
$\cW^\sigma=\la\ol{p}, W, R, v^\sigma\ra$ over $\ol{p}$
by setting
\[
\cW^\sigma, x \Vdash p_i
\quad\text{iff}\quad
\cW, x \Vdash \sigma(p_i)
\]
for all $x\in W$ and $p_i\in\ol{p}$.

Thus, each substitution $\sigma$ induces an operator
$(-)^\sigma$ on Kripke models.
This operator clearly commutes with taking generated
submodels: for any Kripke model $\cW$ over $\ol{q}$
and any node $x\in\cW$, we have
$(\cW^\sigma)_x=(\cW_x)^\sigma$.
Hence, the notation $\cW^\sigma_x$ is unambiguous.
The following proposition provides a fundamental semantic
tool for working with unifiers in the logics $\K_n$.

\begin{proposition} \label{prop:semantic-tool}
Let $\phi\in\Fm(\ol{p})$,
$\sigma:\Fm(\ol{p})\to\Fm(\ol{q})$ be a substitution,
and $n\geq 1$.
Then the following hold:
\benr
   \item for every Kripke model $\cW$ over $\ol{q}$ and
every $x\in\cW$,
\[
\cW^\sigma, x \Vdash \phi
\quad\text{iff}\quad
\cW, x \Vdash \sigma(\phi).
\]
In particular, $\cW^\sigma\vDash\phi$ iff
$\cW\vDash\sigma(\phi)$;

    \item $\K_n\vdash\sigma(\phi)$ iff
    $\cT^\sigma\vDash\phi$ for every $n$-tree $\cT$
    over $\ol{q}$;

\item for every substitution
$\tau:\Fm(\ol{q})\to\Fm(\ol{r})$ and every
Kripke model $\cW$ over $\ol{r}$, we have
$\cW^{\,\tau\sigma}=(\cW^{\,\tau})^\sigma$
(note the reversed order).
\eenr
\end{proposition}

\begin{proof}
(i) follows by a straightforward induction on the
construction of $\phi$.

(ii) follows from (i) and
Theorem~\ref{th1:compteness-theorem}.

(iii) for every $x\in\cW$ and $p\in\ol{p}$, we have
\[
(\cW^{\,\tau})^\sigma, x \Vdash p
\overset{def}{\Longleftrightarrow}
\cW^{\,\tau}, x \Vdash \sigma(p)
\overset{\text{(i)}}{\Longleftrightarrow}
\cW, x \Vdash \tau(\sigma(p))
\overset{def}{\Longleftrightarrow}
\cW^{\,(\tau\sigma)}, x \Vdash p,
\]
which establishes the desired equality.
\end{proof}

A formula $\phi\in\Fm(\ol{p})$ is called
\textit{$L$-projective} iff there exists an $L$-unifier
$\sigma:\Fm(\ol{p})\to\Fm(\ol{p})$ of $\phi$ such that
for every $p\in\ol{p}$,
\begin{equation} \label{projective_condition}
    \phi\vdash_L\sigma(p)\leftrightarrow p.
    \tag{P}
\end{equation}
In this case, $\sigma$ is called an \textit{$L$-projective
unifier} of $\phi$.

Recall that a projective unifier of a formula is necessarily
a most general unifier of that formula
(see \cite{ghilardi2000best}; the argument does not require
transitivity).
Moreover, by induction on the construction of $\psi$,
one easily verifies that condition
(\ref{projective_condition}) is equivalent to
\[
\phi\vdash_L\sigma(\psi)\leftrightarrow\psi
\quad\text{for all }\psi\in\Fm(\ol{p}).
\]
We shall also use the following elementary property
of substitutions satisfying (\ref{projective_condition}).

\begin{proposition} \label{projective_composition}
Let $\tau, \sigma:\Fm(\ol{p})\to\Fm(\ol{p})$
be substitutions satisfying (\ref{projective_condition}).
Then their composition
$\tau\sigma:\Fm(\ol{p})\to\Fm(\ol{p})$
also satisfies (\ref{projective_condition}), regardless
of whether $\tau$ and $\sigma$ unify $\phi$.
\end{proposition}
\section{Projectivity and the extension property}
\label{sec4:proj-and-extension}

In this section, we provide a semantic characterization
of $\K_n$-projective formulas for every $n\geq 1$,
following Ghilardi's approach \cite{ghilardi2000best}.

We first introduce the $\K_n$-extension property, whose
definition essentially coincides with that of Ghilardi.
However, since $\K_n$ is not transitive for $n\geq 3$,
we must bear in mind that not every node of a generated
submodel is directly accessible from its root.

\bd
A \textit{variant} of an $n$-tree
$\cT=\la\ol{p}, T, R, r, v\ra$ over $\ol{p}$ is an
$n$-tree $\cT'=\la\ol{p}, T, R, r, v'\ra$ over $\ol{p}$
such that $v$ and $v'$ agree at every node $x\neq r$.
A class $M$ of $n$-trees over $\ol{p}$ is said to have
the \textit{$\K_n$-extension property} iff for every
$n$-tree $\cT=\la\ol{p}, T, R, r, v\ra$ over $\ol{p}$
such that $\cT_x\in M$ for all $x\neq r$, there exists
a variant $\cT'$ of $\cT$ belonging to $M$.
\ed

The main idea of the proof of the following theorem is
that, once we compose all the basic substitutions into
a single substitution $\theta_\phi$, at most $n$
applications of $\theta_\phi$ suffice to transform
any $n$-tree into one satisfying $\phi$.
The boundedness of height thus allows us to avoid
the more involved arguments concerning minimal ranks
and bisimulation equivalence classes employed in
Ghilardi's proof.

\bt \label{theorem1: projectivity and ext}
For every $n\geq 1$, a formula $\phi\in\Fm(\ol{p})$
is $\K_n$-projective iff the class
$\mathrm{MOD}^n_{\ol{p}}(\phi)$ has the
$\K_n$-extension property.
\et

\bp
The (only if) direction is immediate.
Let $\sigma$ be a $\K_n$-projective unifier of $\phi$
and let $\cT=\la T, R, r, v\ra$ be an $n$-tree such that
$\cT_x\in\mathrm{MOD}^n_{\ol{p}}(\phi)$ for every
$x\neq r$.
By Proposition~\ref{prop:semantic-tool},
$\cT^\sigma\vDash\phi$, while the projectivity
condition~\eqref{projective_condition} ensures that
$\cT^\sigma$ agrees with $\cT$ at every non-root node.
Thus, $\cT^\sigma$ is the desired variant of $\cT$.

We prove the (if) direction through a sequence of lemmas.
We begin by introducing our basic substitutions.
For every subset $A\subseteq\ol{p}$, we define
\[
\theta^A_\phi(p):=
\begin{cases}
    (\bx^{<n}\phi)\imp p,
    &\text{if }p\in A;\\
    (\bx^{<n}\phi)\land p,
    &\text{otherwise}.
\end{cases}
\]
Clearly, all such substitutions satisfy the projectivity
condition~\eqref{projective_condition} with respect to
$\phi$ in $\K_n$.
The following lemma describes their action on $n$-trees:
if an $n$-tree $\cT$ satisfies $\phi$, then
$\theta^A_\phi$ leaves $\cT$ unchanged; otherwise,
it makes precisely the variables from $A$ true at
the root of $\cT$.

\bl \label{lemma1: effect of theta}
Let $\phi\in\Fm(\ol{p})$, let $\cT$ be an $n$-tree
over $\ol{p}$ with root $r$, and let $A\subseteq\ol{p}$.
Then the following hold:
\begin{itemize}
    \item $\cT\vDash\phi$ implies
    $\cT^{\theta^A_\phi}=\cT$;

    \item $\cT\nvDash\phi$ implies that
    $\cT^{\theta^A_\phi}, r \Vdash p$ iff $p\in A$,
    for every $p\in\ol{p}$.
\end{itemize}
\el

\bp
By definition,
\[
\cT^{\theta^A_\phi}, x \Vdash p
\quad\text{iff}\quad
\cT, x \Vdash\theta^A_\phi(p)
\]
for every $x\in\cT$ and $p\in\ol{p}$.
If $\cT\vDash\phi$, then
$\cT, x \Vdash\bx^{<n}\phi$ for every $x\in\cT$.
Consequently,
$\cT, x \Vdash\theta^A_\phi(p)\eqv p$,
which proves the first claim.

If $\cT\nvDash\phi$, then
$\cT, r \nVdash\bx^{<n}\phi$, since every node of
$\cT$ is reachable from $r$ along an $R$-path of
length at most $n-1$.
This is precisely why we use $\bx^{<n}\phi$ in the
definition of $\theta^A_\phi$.
Hence, by definition of $\theta^A_\phi$,
$\cT, r \Vdash\theta^A_\phi(p)$ iff $p\in A$.
\ep

\bl \label{lemma2: unification all models}
Suppose that $\phi\in\Fm(\ol{p})$ and that
$\mathrm{MOD}^n_{\ol{p}}(\phi)$ has the
$\K_n$-extension property.
Let $\cT$ be an $n$-tree over $\ol{p}$ with root $r$
such that $\cT_x\in\mathrm{MOD}^n_{\ol{p}}(\phi)$
for every $x\neq r$.
Then there exists a subset $A\subseteq\ol{p}$ such that
$\cT^{\theta^A_\phi}\vDash\phi$.
\el

\bp
By the $\K_n$-extension property, there exists a
variant $\cT'$ of $\cT$ such that $\cT'\vDash\phi$.
Let $A$ be the set of all propositional variables
satisfied at the root of $\cT'$.
If $\cT\vDash\phi$, the claim follows immediately
from the first part of Lemma~\ref{lemma1: effect of theta}.
Otherwise, since $\cT_x\vDash\phi$ for every $x\neq r$,
the same lemma, together with the fact that substitutions
commute with taking generated submodels, yields
$\cT^{\theta^A_\phi}=\cT'$.
Hence, $\cT^{\theta^A_\phi}\vDash\phi$.
\ep

We now define a substitution $\theta_\phi$ as the
composition
\[
\theta_\phi:=
\theta^{A_1}_\phi\circ
\theta^{A_2}_\phi\circ\cdots\circ
\theta^{A_k}_\phi,
\]
where $A_1, A_2, \ldots, A_k$ is an arbitrary
enumeration of all subsets of $\ol{p}$.
By Proposition~\ref{projective_composition},
$\theta_\phi$ also satisfies the projectivity
condition~\eqref{projective_condition}.

Observe that, by Lemma~\ref{lemma1: effect of theta},
every basic substitution leaves unchanged any
generated submodel satisfying $\phi$.
Moreover, as in Ghilardi's proof
\cite{ghilardi2000best}, a single application of
$\theta_\phi$ ensures that $\phi$ becomes true
at every \textit{frontier node}, i.e.\ every node
$x\in\cT$ such that $\cT, x \nVdash\phi$ and
$\cT, y \Vdash\phi$ for every
$y\in\cT_x\setminus\{x\}$.
Indeed, the proper generated submodels of $\cT_x$
remain unchanged throughout the application of
$\theta_\phi$, and Lemma~\ref{lemma2: unification all models}
guarantees that one of the basic substitutions
makes $\phi$ true at $x$, unless this has already
been achieved by a preceding substitution.
In either case, the resulting generated submodel
satisfies $\phi$ and remains unchanged under all
subsequent substitutions.

As a result, since the height of an $n$-tree is bounded
by $n$, at most $n$ applications of $\theta_\phi$ suffice
to transform any $n$-tree $\cT$ into one satisfying $\phi$. Thus, by Proposition~\ref{prop:semantic-tool}, the substitution
$\theta:=(\theta_\phi)^n$ is the desired
$\K_n$-projective unifier of $\phi$.
\ep

\bcor \label{cor:decid-project}
The set of $\K_n$-projective formulas is decidable.
\ecor

\bp
The proof of Theorem~\ref{theorem1: projectivity and ext}
shows that a formula $\phi$ is $\K_n$-projective iff
the substitution $\theta:=(\theta_\phi)^n$ is a
$\K_n$-unifier of $\phi$.
Since $\theta$ can be effectively constructed from
$\phi$ and $\K_n$ is decidable, it suffices to check
whether $\K_n\vdash\theta(\phi)$.
\ep

\bex
The formula $\phi:=p\imp\bx p$ is $\K_n$-projective:
the extension property is satisfied by assigning
$p$ the value false at the root.
In fact, the substitution $p\mapsto\bx^{<n}p$
is a $\K_n$-projective unifier of $\phi$.
This contrasts with the case of $\K$, where
Je\v{r}\'abek \cite{jevrabek2015blending} used
a characterization of the unifiers of $\phi$
to establish that $\K$ has nullary unification type.
\eex

It is well known that projectivity is preserved
under normal extensions of modal logics.
Hence, every $\K$-projective formula is also
$\K_n$-projective for every $n\geq 1$.
The preceding example shows that the converse fails:
the formula $p\imp\bx p$ is $\K_n$-projective
for every $n\geq 1$, yet it is not $\K$-projective (the latter is shown in \cite{jevrabek2015blending}).

To proceed, we introduce the following construction
of sums of trees.
Let \linebreak
$\{\cT_i:=\la\ol{p}, T_i, R_i, r_i, v_i\ra\}_{i\in I}$
be a finite family of $(n-1)$-trees over $\ol{p}$,
with pairwise disjoint sets of nodes.
The \textit{sum} of this family, denoted by
$\sum_{i\in I}\cT_i$, is the $n$-tree
$\cT=\la\ol{p}, T, R, r, v\ra$ obtained by adding
a new root $r$ to the disjoint union of the trees
$\cT_i$ and connecting $r$ to each of their roots.
More precisely,
\[
T=\bigsqcup_{i\in I}T_i\cup\{r\},
\qquad
R=\bigsqcup_{i\in I}R_i\cup
\{(r, r_i)\mid i\in I\},
\]
and $v(p)=\bigcup_{i\in I}v_i(p)$ for every
$p\in\ol{p}$.
In particular, no propositional variable is
satisfied at~$r$.

For some classes of $n$-trees, the $\K_n$-extension property can be
equivalently formulated in terms of sums, as the following remark shows.

\brem \label{rem:extension property}
Let $M$ be a class of $n$-trees over $\ol{p}$ closed
under isomorphisms and taking generated submodels.
Then $M$ has the $\K_n$-extension property iff for
every finite (including empty) family $\{\cT_i\}_{i\in I}$ of
$(n-1)$-trees from $M$, there exists a variant of
the sum $\sum_{i\in I}\cT_i$ belonging to $M$.
\erem
\section{\texorpdfstring{Finitary unification type of $\K_n$}{}}
\label{sec5:finit-unif-in-Kn}

In this section, we establish the finitary unification
type of the logics $\K_n$ and the decidability of
their unification problems.
Following Ghilardi \cite{ghilardi2000best}, we say that
a class $M$ of $n$-trees over $\ol{p}$ is
\textit{$\leq_k$-closed} iff, for every $n$-tree $\cT$
over $\ol{p}$, if for every node $x\in\cT$ there exist
an $n$-tree $\cU\in M$ and a node $y\in\cU$ such that
$\cT_x\sim_k\cU_y$, then $\cT$ itself belongs to $M$.

Throughout this section, unless otherwise stated,
$n$ is an arbitrary integer greater than or equal to~$2$.

\bpr \label{prop1: <_k-closure}
Let $M$ be a class of $n$-trees over $\ol{p}$.
Then $M$ is $\leq_k$-closed iff
$M=\mathrm{MOD}^n_{\ol{p}}(\psi)$ for some formula
$\psi\in\Fm(\ol{p})$ with $d(\psi)\leq k$.
\epr

\bp
The (if) direction is immediate by
Proposition~\ref{bissimulation}.
For the converse direction, we use the $k$-characteristic
formulas from Proposition~\ref{prop_char_form}.
We define
\[
\psi:=\bigvee_{\cT\in M}\bigvee_{x\in\cT}X^k_{\cT_x},
\]
where we take only one disjunct from each equivalence
class of characteristic formulas.
The resulting disjunction is finite, since there are
only finitely many $k$-bisimilarity classes of $n$-trees
over $\ol{p}$.

By reflexivity of $\sim_k$, we immediately obtain
$M\subseteq\mathrm{MOD}^n_{\ol{p}}(\psi)$.
For the converse inclusion, suppose that
$\cT\in\mathrm{MOD}^n_{\ol{p}}(\psi)$.
Then, for every $x\in\cT$, one of the disjuncts of
$\psi$ is satisfied at $x$.
Hence, by condition~\eqref{proposition_closure}
and the $\leq_k$-closure of $M$, we have
$\cT\in M$, whence
$\mathrm{MOD}^n_{\ol{p}}(\psi)\subseteq M$.
\ep

For a class $M\subseteq\mathrm{MOD}^n_{\ol{p}}$
of $n$-trees over $\ol{p}$, we define
\[
M_k:=\{\cT\in\mathrm{MOD}^n_{\ol{p}}
\mid \al{x\in\cT}\ex{\cU\in M}\ex{y\in\cU}
(\cT_x\sim_k\cU_y)\}.
\]

\bpr \label{prop3:MOD(psi)}
Let $M$ be a class of $n$-trees over $\ol{p}$
and let $k\geq 0$.
Then $M\subseteq M_k$ and
$M_k=\mathrm{MOD}^n_{\ol{p}}(\psi)$ for some
$\psi\in\Fm(\ol{p})$ with $d(\psi)\leq k$.
\epr

\bp
The inclusion $M\subseteq M_k$ is immediate.
By Proposition~\ref{prop1: <_k-closure}, it suffices
to verify that $M_k$ is $\leq_k$-closed.
Suppose that for some $n$-tree $\cT$ we have
\[
\al{x\in\cT}\ex{\cU\in M_k}\ex{y\in\cU}
(\cT_x\sim_k\cU_y).
\]
By definition of $M_k$, for each such $\cU$ we have
\[
\al{y\in\cU}\ex{\cU'\in M}\ex{z\in\cU'}
(\cU_y\sim_k\cU'_z).
\]
Thus, by transitivity of $\sim_k$, we obtain
\[
\al{x\in\cT}\ex{\cU'\in M}\ex{z\in\cU'}
(\cT_x\sim_k\cU'_z),
\]
whence $\cT\in M_k$.
\ep

A class $M$ of $n$-trees is called \textit{stable}
iff $\cT\in M$ implies $\cT_x\in M$ for every
$x\in\cT$.

\bpr \label{prop2: extM -> extM_n}
Let $M\subseteq\mathrm{MOD}^n_{\ol{p}}$ be a stable
class of $n$-trees closed under isomorphisms.
If $M$ has the $\K_n$-extension property, then
$M_{n-1}$ has the $\K_n$-extension property as well.
\epr

\bp
The main idea of the proof relies on the observation
that two $n$-trees of different heights cannot be
$(n-1)$-bisimilar (see
Remark~\ref{rem2: bisimulation for trees}).

Suppose that $\cT=\la T, R, r, v\ra$ is an $n$-tree
such that $\cT_x\in M_{n-1}$ for every $x\neq r$.
By definition of $M_{n-1}$ and the stability of $M$,
for every $R$-successor $x$ of the root $r$ there exists
an $n$-tree $\cU^x\in M$ such that
$\cT_x\sim_{n-1}\cU^x$.

Since the height of $\cT_x$ for any $x\neq r$
is at most $n-1$, the height of $\cU^x$ is also at most
$n-1$, by the observation at the beginning of the proof.
Therefore, the sum $\cU:=\sum_{rRx}\cU^x$ is an
$n$-tree, and we can apply
Remark~\ref{rem:extension property} to obtain a variant
$\cU'\in M$ of $\cU$.
We then define a variant $\cT'$ of $\cT$ by assigning
to its root the valuation at the root of $\cU'$.

It is straightforward to verify that
$\cT'\sim_{n-1}\cU'$: the valuations at their roots
coincide, and the zig-zag conditions follow directly
from the construction.
Hence, by Remark~\ref{rem2: bisimulation for trees}, every generated submodel of $\cT'$ is
$(n-1)$-bisimilar to some generated submodel
of $\cU'\in M$, whence $\cT'\in M_{n-1}$.
\ep

\bpr \label{prop4}
For every $n\geq 1$ and every $\phi\in\Fm(\ol{p})$,
there exists a formula $\psi\in\Fm(\ol{p})$ such that
$d(\psi)\leq n-1$ and $\K_n\vdash\phi\eqv\psi$.
\epr

\bp
We proceed by induction on $n$.
For $n=1$, the claim is immediate, since
$\K_1\vdash\bx\chi\eqv\top$ for every formula $\chi$.
Suppose that the claim holds for $n$.
By Lemma~\ref{lem:modal properties-for-K} (ii)
and the normality of $\K_{n+1}$,
$\K_n\vdash\chi\eqv\chi'$ implies
$\K_{n+1}\vdash\bx\chi\eqv\bx\chi'$.

Thus, by the induction hypothesis, every boxed formula
$\bx\chi$ over $\ol{p}$ is equivalent in $\K_{n+1}$
to a formula $\bx\chi'$ with $d(\chi')\leq n-1$.
Since every modal formula is a Boolean combination
of propositional variables and boxed formulas,
we obtain the desired claim for $n+1$.
\ep

Before establishing finitary unification for $\K_n$,
we observe that its unification type cannot be unitary
for $n\geq 2$.
Indeed, the formula $\bx p\vee\bx q$ has two
$\K_n$-unifiers
\[
\sigma:p\mapsto\top,\ q\mapsto\bot
\quad\text{and}\quad
\tau:p\mapsto\bot,\ q\mapsto\top
\]
with no common more general $\K_n$-unifier.
To see this, observe that, by taking sums of
$(n-1)$-trees, we have
$\K_n\vdash\bx\alpha\vee\bx\beta$ iff
$\K_n\vdash\bx\alpha$ or $\K_n\vdash\bx\beta$.
Thus, every unifier of $\bx p\vee\bx q$ unifies
at least one of its disjuncts, whereas $\sigma$
and $\tau$ unify different disjuncts only.

\bt \label{th:finitary-unification-in-Kn}
For every $n\geq 2$, the logic $\K_n:=\K+\bx^n\bot$
has finitary unification type.
\et

\bp
Fix an arbitrary integer $n\geq 2$.
In view of the preceding observation, it suffices
to show that every $\K_n$-unifiable formula has
a finite complete set of $\K_n$-unifiers.
Our plan is as follows.

By Proposition~\ref{prop4}, in the unification
problem for $\K_n$ we may restrict the modal depth
of the input formula to $n-1$.
Thus, let $\phi\in\Fm(\ol{p})$ with $d(\phi)\leq n-1$,
and let $\sigma:\Fm(\ol{p})\to\Fm(\ol{q})$
be a $\K_n$-unifier of $\phi$.
We shall show that there exists a $\K_n$-projective
formula $\pi\in\Fm(\ol{p})$ such that:
\begin{itemize}
    \item $\sigma$ is a $\K_n$-unifier of $\pi$;
    \item $\pi\vdash_{\K_n}\phi$;
    \item $d(\pi)\leq n-1$.
\end{itemize}
In this case, if $\theta$ is a $\K_n$-projective
unifier of $\pi$, the second condition implies
$\K_n\vdash\theta(\phi)$.
Moreover, by the first condition, $\sigma$ is less
general in $\K_n$ than $\theta$ (recall that
projective unifiers are necessarily most general
unifiers).
Since, up to provable equivalence, there are only
finitely many formulas in $\Fm(\ol{p})$ of modal
depth at most $n-1$, this will complete the proof.

To construct such a formula $\pi$, we define a class
$M$ of $n$-trees over $\ol{p}$ by
\[
M:=\{\cU^\sigma\mid\cU\in\mathrm{MOD}^n_{\ol{q}}\}.
\]
The class $M$ is clearly stable and closed under
isomorphisms.
Moreover, by Remark~\ref{rem:extension property},
it is straightforward to see that $M$ has the
$\K_n$-extension property: if
$\{\cU_i^\sigma\}_{i\in I}$ is a finite family of
$(n-1)$-trees from $M$, then the $n$-tree
$(\sum_{i\in I}\cU_i)^\sigma$ is a variant of
the sum $\sum_{i\in I}\cU_i^\sigma$
(recall that $(-)^\sigma$ commutes with taking
generated submodels).

We can now apply Proposition~\ref{prop2: extM -> extM_n}
to conclude that the class $M_{n-1}$ has the
$\K_n$-extension property as well.
Moreover, by Proposition~\ref{prop3:MOD(psi)},
there exists a formula $\pi\in\Fm(\ol{p})$ with
$d(\pi)\leq n-1$ such that
$M_{n-1}=\mathrm{MOD}^n_{\ol{p}}(\pi)$.
Hence, by Theorem~\ref{theorem1: projectivity and ext},
$\pi$ is $\K_n$-projective.

Let us check the remaining conditions on $\pi$.
Since $\sigma$ is a $\K_n$-unifier of $\phi$,
Proposition~\ref{prop:semantic-tool} yields
$M\subseteq\mathrm{MOD}^n_{\ol{p}}(\phi)$.
Since $d(\phi)\leq n-1$, by
Proposition~\ref{bissimulation}, satisfaction of $\phi$
is preserved in passing from $M$ to $M_{n-1}$.
Hence,
\[
\mathrm{MOD}^n_{\ol{p}}(\pi)=M_{n-1}
\subseteq\mathrm{MOD}^n_{\ol{p}}(\phi),
\]
and we obtain $\pi\vdash_{\K_n}\phi$ by
Theorem~\ref{th:strong-completeness}.
It only remains to show that $\sigma$ is a
$\K_n$-unifier of $\pi$.
Indeed, for every $n$-tree $\cT$ over $\ol{q}$,
we have
$\cT^\sigma\in M\subseteq M_{n-1}
=\mathrm{MOD}^n_{\ol{p}}(\pi)$,
and Proposition~\ref{prop:semantic-tool} completes
the proof.
\ep

The following definition adapts Ghilardi's notion
of a projective approximation \cite{ghilardi2000best}
to the setting of $\K_n$.
The key adjustment is that, instead of bounding
the modal depth of the approximating formulas by
the modal depth of the input formula $\phi$,
we impose a uniform bound of~$n-1$.

\bd \label{proj_approx}
A \textit{$\K_n$-projective approximation} of a formula
$\phi\in\Fm(\ol{p})$ is a finite set $\Pi^n_\phi$
of formulas satisfying the following conditions:
\benr
    \item \label{def_1}
    every $\pi\in\Pi^n_\phi$ belongs to $\Fm(\ol{p})$,
    is $\K_n$-projective, has modal depth at most $n-1$,
    and satisfies $\pi\vdash_{\K_n}\phi$;

    \item for every formula $\psi$ satisfying the
    requirements in {\upshape(\ref{def_1})}, there
    exists $\pi\in\Pi^n_\phi$ such that
    $\psi\vdash_{\K_n}\pi$.
\eenr
\ed

Observe that, for every $n\geq 2$ and every formula
$\phi$, there are only finitely many formulas satisfying
the conditions in {\upshape(\ref{def_1})} up to
provable equivalence.
In particular, we may choose $\Pi^n_\phi$ to contain
exactly one representative of each such equivalence
class.
With this choice understood, we shall simply speak
of \textit{the} $\K_n$-projective approximation
of $\phi$.

Reformulating the proof of
Theorem~\ref{th:finitary-unification-in-Kn} in terms
of projective approximations, we obtain the following
stronger result.
Here we use the notation $\phi\ad[\,\K_n]\Pi^n_\phi$
for a \emph{generalized admissible rule}, meaning
that every $\K_n$-unifier of $\phi$ is also a
$\K_n$-unifier of some formula in the finite set
$\Pi^n_\phi$.

\bt \label{th:n-approxim}
For every formula $\phi\in\Fm(\ol{p})$ and every
$n\geq 2$, there exists a finite $\K_n$-projective
approximation $\Pi^n_\phi$ such that
$\phi\ad[\,\K_n]\Pi^n_\phi$.
Moreover, $\Pi^n_\phi$ is effectively computable.
\et

\bp
The first claim follows directly from the proof of
Theorem~\ref{th:finitary-unification-in-Kn} and
the definition of a $\K_n$-projective approximation.
For the second claim, we can effectively construct
a finite set of representatives of all formulas
over $\ol{p}$ of modal depth at most $n-1$ up to
provable equivalence.
By Corollary~\ref{cor:decid-project} and
Lemma~\ref{lem:modal properties-for-K} (i),
we can effectively check which of these formulas
satisfy the conditions in {\upshape(\ref{def_1})}.
\ep

\bcor \label{cor:decid-in-Kn}
The unification problem for $\K_n$ is decidable.
\ecor

\bp
We present two proofs of this corollary.
\ben
    \item If a formula $\phi$ is unifiable in $\K_n$,
    then it has a ground $\K_n$-unifier.
    By Proposition~\ref{prop4}, there are, up to
    provable equivalence, only finitely many ground
    substitutions on the variables of $\phi$.
    Hence, we can effectively check whether any
    of them unifies $\phi$.

    \item By Theorem~\ref{th:n-approxim}, we can
    effectively construct a $\K_n$-projective
    approximation $\Pi^n_\phi$ of $\phi$.
    If $\Pi^n_\phi=\varnothing$, then $\phi$
    is not unifiable in $\K_n$.
    Otherwise, there exists a $\K_n$-projective
    formula $\pi$ such that $\pi\vdash_{\K_n}\phi$,
    whence any unifier of $\pi$
    is a $\K_n$-unifier of $\phi$.
\een
\ep

As a final application of projective approximations,
we turn to the problem of admissibility of rules
in the logics $\K_n$.
Recall that a rule $\phi/\psi$ is said to be
\textit{admissible} in $L$ (denoted by
$\phi\ad[L]\psi$) iff every $L$-unifier of $\phi$
is also an $L$-unifier of $\psi$.

\bcor \label{cor:admis-rules-in-Kn}
For every $n\geq 2$ and all formulas $\phi$ and
$\psi$ over $\ol{p}$,
\[
\phi\ad[\,\K_n]\psi
\quad\text{iff}\quad
\al{\pi\in\Pi^n_\phi}(\pi\vdash_{\K_n}\psi).
\]
Hence, the problem of admissibility of rules
in $\K_n$ is decidable.
\ecor

\bp
The (if) direction follows immediately from
Theorem~\ref{th:n-approxim}.
For the converse direction, let
$\pi\in\Pi^n_\phi$ and let $\sigma$ be a
$\K_n$-projective unifier of $\pi$.
Since $\pi\vdash_{\K_n}\phi$ and
$\phi\ad[\,\K_n]\psi$, we have
$\K_n\vdash\sigma(\psi)$.
By the projectivity condition,
$\pi\vdash_{\K_n}\sigma(\psi)\eqv\psi$,
whence $\pi\vdash_{\K_n}\psi$.
Decidability follows from
Theorem~\ref{th:n-approxim} and
Lemma~\ref{lem:modal properties-for-K} (i).
\ep

\brem
It can be shown (we omit the details) that the
arguments in Sections~\ref{sec4:proj-and-extension}
and~\ref{sec5:finit-unif-in-Kn} can also be adapted
to the logics $\K+\mathsf{Alt}_k+\bx^n\bot$
for $k\geq 1$ and $n\geq 2$, where
\[
\mathsf{Alt}_k:=
\bx p_1\vee\bx(p_1\imp p_2)\vee\cdots\vee
\bx(p_1\land\ldots\land p_k\imp p_{k+1})
\]
is Segerberg's axiom \cite{segerberg1971essay},
which characterizes Kripke frames $\la W,R\ra$
in which every node has at most $k$ distinct
$R$-successors.

Under the appropriate restriction to trees of
branching degree at most $k$, the semantic
characterization of projective formulas in
Theorem~\ref{theorem1: projectivity and ext}
remains valid, and the proof of
Theorem~\ref{th:finitary-unification-in-Kn}
yields a finite complete set of unifiers
for every unifiable formula.

For $k\geq 2$, the preceding argument establishing
non-unitarity also applies, whence
$\K+\mathsf{Alt}_k+\bx^n\bot$ has finitary
unification type. To the best of our knowledge,
this result is new.

For $k=1$, the logic $\K+\mathsf{Alt}_1+\bx^n\bot$
was shown to have unitary unification type by
Balbiani et al.\
\cite{balbiani2020unificationtypesmodallogics}.
Combining the above result with the filtering
property established in
\cite{balbiani2023remarks} yields an alternative
proof of their result.
\erem

\section{\texorpdfstring{Generalized $\K_n$-admissible rules}{}}
\label{sec7:bases}

In this section, we introduce the necessary background on
generalized admissible rules and, building on the results
of the previous sections, obtain their characterization
for the logics $\K_n$.
Our approach follows Jeřábek's original paper
\cite{jevrabek2005admissible}, where the corresponding
framework was developed for a certain class of transitive
modal logics.
Again, the lack of transitivity requires us to modify
several key steps of his argument, so we present the
proof in full.

\subsection{\texorpdfstring{Generalized admissible rules and AR-systems}{}}

A \textit{generalized rule} is a pair of finite sets
of formulas, which we depict as
\[
\dfrac{\phi_1, \ldots, \phi_k}{\psi_1, \ldots, \psi_l}.
\]
A generalized rule is called \textit{$L$-admissible}
(denoted by
$\phi_1, \ldots, \phi_k\ad[L]\psi_1, \ldots, \psi_l$)
iff for every common $L$-unifier $\sigma$ of
$\phi_1, \ldots, \phi_k$, there exists
$j\in\{1, \ldots, l\}$ such that $\sigma$ is also
an $L$-unifier of $\psi_j$.

An \textit{$\mathrm{AR}$-system} over $L$ is a set $A$
of sequents of the form $\Gamma\ar\Delta$, where
$\Gamma$ and $\Delta$ are finite sets of formulas,
which contains all sequents $\Gamma\ar\phi$ such that
$\Gamma\vdash_L\phi$ (recall that (Nec) is allowed
in such derivations) and is closed under the following
rules:
\begin{multicols}{2}
\benr
    \item
    \RightLabel{(\textit{Sub})}
    \AxiomC{$\Gamma\ar\Delta$}
    \UnaryInfC{$\sigma(\Gamma)\ar\sigma(\Delta)$}
    \DisplayProof

    \item
    \RightLabel{(\textit{Weak})}
    \AxiomC{$\Gamma\ar\Delta$}
    \UnaryInfC{$\Gamma', \Gamma\ar\Delta, \Delta'$}
    \DisplayProof

    \item
    \RightLabel{(\textit{Cut})}
    \AxiomC{$\Gamma\ar\phi, \Delta$}
    \AxiomC{$\Pi, \phi\ar\Sigma$}
    \BinaryInfC{$\Gamma, \Pi\ar\Delta, \Sigma$}
    \DisplayProof
\eenr
\end{multicols}

A set $X$ of sequents (which we assume to be closed
under substitutions) \textit{axiomatizes} an
$\mathrm{AR}$-system $A$ over $L$ if $A$ is the smallest
$\mathrm{AR}$-system over $L$ containing $X$.

The following proposition is immediate.

\bpr
The set of all generalized $L$-admissible rules forms
an $\mathrm{AR}$-system over $L$.
\epr

We call any axiomatization of generalized $L$-admissible
rules a \textit{basis}.
As announced in the introduction, we shall prove that
the sequents
\begin{equation} 
    \bx\phi\imp\bigvee_{i<k}\bx\psi_i
    \ar
    \{\phi\land\bx^{n-1}\bot\imp\psi_i\mid i<k\}
    \tag{$\star_n$}
\end{equation}
form a basis of generalized $\K_n$-admissible rules.

Our basis differs from Je\v{r}\'abek's basis for
$\mathsf{GL}+\bx^n\bot$
only in that we omit the dotted box $\bxd$ in the
conclusion. While this modification makes no difference
for $n=2$, Je\v{r}\'abek's basis does not survive
the passage to the non-transitive setting.

Indeed, for $n\geq 3$, the rule
\[
\bx p\imp\bx\bx p
\ar
p\land\bx^{n-1}\bot\imp\bx p
\]
is $\K_n$-admissible but not admissible in
$\mathsf{GL}+\bx^n\bot$, where its premise is a theorem
and its conclusion is not. It therefore cannot be derived over $\K_n$ from
Je\v{r}\'abek's basis.

In what follows, we denote by $\mathrm{AR}_n$ the
$\mathrm{AR}$-system over $\K_n$ axiomatized by
\eqref{eq:bases_n}, allowing $k=0$.

\subsection{\texorpdfstring{The auxiliary logic $\K_n^\bx$ and its sequent calculus}{}}

We begin by introducing an auxiliary modal logic
$\K_n^\bx$ with (MP) as its only inference rule
and then show that it provides a faithful representation
of derivability in $\mathrm{AR}_n$.

\bd
We define $\K_n^\bx$ to be the modal logic axiomatized
by the detachment rule, all theorems of $\K_{n+1}$,
the schema $\bx\phi\imp\bx\bx\phi$, and all formulas
of the form
\[
\bigwedge\bx\Gamma\imp\bigvee\bx\Delta
\]
for every instance $\Gamma\ar\Delta$ of
\eqref{eq:bases_n}.
\ed

The reason for including the transitivity axiom
in the definition of $\K_n^\bx$, even though $\K_n$
itself need not be transitive, is that the rule
$p\ar\bx p$ is clearly $\K_n$-admissible.
Under the intended translation of generalized rules
into modal formulas, whose faithfulness is established
in the following proposition, this rule corresponds
precisely to $\bx p\imp\bx\bx p$.

Note, however, that although $\K_n^\bx$ is closed
under (Sub), it need not be normal.
Indeed, the completeness theorem for $\K_n^\bx$,
proved later in Theorem~\ref{th:comleteness-for-box},
readily implies that
$\bx(\bx p\imp\bx\bx p)\notin\K_n^\bx$ for $n\geq 3$,
so that $\mathsf{K4}\nsubseteq\K_n^\bx$.
We therefore cannot directly apply Je\v{r}\'abek's
argument for the equivalence of (i) and (ii)
\cite[Lemma 2.3]{jevrabek2005admissible}
and provide a separate proof.

Let $GK_n^\bx$ be the extension of the classical
propositional Gentzen calculus $GK$ with (Cut)
by initial sequents of the form
\[
\bx\Gamma\Longrightarrow\bx\Delta
\]
for every $\mathrm{AR}_n\vdash\Gamma\ar\Delta$.
We regard boxed formulas as propositional atoms
and treat the antecedent and succedent of a sequent
as finite sets of formulas.
Compared with the calculus introduced in
\cite[Lemma 2.3]{jevrabek2005admissible}, our formulation
is slightly different, which makes the proof of the
following proposition more transparent.

\bpr \label{prop:boxed-logic}
The following conditions are equivalent:
\benr
    \item $\mathrm{AR}_n\vdash\Gamma\ar\Delta$;
    \item $\K_n^\bx\vdash
    \bigwedge\bx\Gamma\imp\bigvee\bx\Delta$;
    \item $GK_n^\bx\vdash
    \bx\Gamma\Longrightarrow\bx\Delta$.
\eenr
\epr

\bp
(i)$\Imp$(ii).
Suppose that $\Gamma\vdash_{\K_n}\phi$.
By both parts of
Lemma~\ref{lem:modal properties-for-K}, we obtain
\[
\K_{n+1}\vdash
\bx\bigl(\bx^{<n}(\bigwedge\Gamma)\imp\phi\bigr).
\]
Using the transitivity schema and the normality axiom,
we have
\[
\K_n^\bx\vdash
\bigwedge\bx\Gamma\imp\bx\bx^{<n}(\bigwedge\Gamma),
\]
whence
$\K_n^\bx\vdash\bigwedge\bx\Gamma\imp\bx\phi$.
The desired implication now follows by induction on
the derivation of $\Gamma\ar\Delta$ in $\mathrm{AR}_n$.
The cases of (Sub), (Weak), and (Cut) are immediate.

\medskip
\noindent
(ii)$\Imp$(iii).
Regarding boxed formulas as propositional atoms, we show
that $\K_n^\bx\vdash\phi$ implies
$GK_n^\bx\vdash\Longrightarrow\phi$.
By construction, the sequents
\begin{align*}
    \bx(\phi\imp\psi), \bx\phi
        &\Longrightarrow\bx\psi,\\
    \bx\phi
        &\Longrightarrow\bx\bx\phi,\\
        &\Longrightarrow\bx\lambda,
\end{align*}
where $\K_n\vdash\lambda$, are initial sequents of
$GK_n^\bx$.
By Lemma~\ref{lem:modal properties-for-K} (ii),
the last family of sequents includes all boxed
theorems of $\K_{n+1}$.
Thus, by induction on derivations in $\K_{n+1}$,
all theorems of $\K_{n+1}$ are derivable in $GK_n^\bx$
in sequent form: propositional tautologies are derivable
in $GK$, instances of the normality axiom follow from
the first family of initial sequents, and applications
of (Nec) are covered by the last family. The axiom $\bx^{n+1}\bot$ is also covered by the last
family, since $\K_n\vdash\bx^n\bot$.

Moreover, the transitivity schema and the characteristic
formulas of \eqref{eq:bases_n} are derivable from the
corresponding initial sequents by propositional rules.
Since (MP) can be simulated using (Cut), we obtain
\[
GK_n^\bx\vdash
\Longrightarrow\bigwedge\bx\Gamma\imp\bigvee\bx\Delta,
\]
whence, by purely propositional reasoning,
$GK_n^\bx\vdash\bx\Gamma\Longrightarrow\bx\Delta$.

\medskip
\noindent
(iii)$\Imp$(i).
Following \cite[Lemma 2.3]{jevrabek2005admissible},
we shall apply the free-cut elimination theorem.
Recall that an occurrence of a formula is a
\textit{direct ancestor} of another occurrence if
the latter descends from the former without changing
the formula itself.

Let $GK_\mathcal{S}$ be the extension of $GK$ by a
set $\mathcal{S}$ of additional initial propositional
sequents.
A cut in a $GK_\mathcal{S}$-proof is called \textit{free}
if neither occurrence of its cut formula has a direct
ancestor in an initial sequent from $\mathcal{S}$.
A proof containing no free cuts is called
\textit{free-cut free} (the terminology is due to
S.~R.~Buss).

\bt[cf.\ {\cite[Section 1.2.12]{buss1998introduction}}]
For any set $\mathcal{S}$ of sequents, every sequent
derivable in $GK_\mathcal{S}$ has a free-cut free
$GK_\mathcal{S}$-proof.
\et

In our case, regarding boxed formulas as propositional
atoms, we apply this theorem to obtain a $GK_n^\bx$-proof
$\pi$ of $\bx\Gamma\Longrightarrow\bx\Delta$ in which
every cut has at least one occurrence of its cut formula
with a direct ancestor in an additional initial sequent.
Since both the additional initial sequents and the end
sequent contain only boxed formulas, the propositional
subformula property ensures that every formula occurring
in $\pi$ is boxed.
Hence, the only inference rules occurring in $\pi$
are (Cut) and (Weak).

By removing the outermost box from every formula in $\pi$
and replacing $\Longrightarrow$ with $\ar$, we obtain
a derivation of $\Gamma\ar\Delta$ from sequents derivable
in $\mathrm{AR}_n$, using only (Cut) and (Weak). The ordinary initial sequents of the form
$\bx\phi\Longrightarrow\bx\phi$ give rise to
the sequents $\phi\ar\phi$, which are derivable
in $\mathrm{AR}_n$.
Replacing each leaf of this derivation with its
$\mathrm{AR}_n$-proof, we obtain the desired
$\mathrm{AR}_n$-proof of $\Gamma\ar\Delta$.
\ep

\subsection{\texorpdfstring{Soundness and completeness of $\K_n^\bx$}{}}

\bd \label{def:tight-pred}
Let $\la W, R\ra$ be an irreflexive Kripke frame.
We say that a node $x\in W$ is a \textit{tight predecessor}
of a finite set of nodes $\{y_i\in W\mid i<m\}$ if
\[
xRz
\quad\text{iff}\quad
\exists i<m\ (z=y_i)
\]
holds for every $z\in W$. In particular, a node is a tight predecessor of the
empty set iff it is a leaf.
\ed

It is easy to see that the construction of tight predecessors may destroy
the tree structure of Kripke frames.
Therefore, to establish the completeness theorem
for $\K_n^\bx$, we need to work with a wider class
of frames for which the logics $\K_n$ are sound.
An irreflexive Kripke frame $\la W, R\ra$ with no
$R$-cycles is called an \textit{$n$-frame} if $W$ is
finite and the height of every node of $W$ is at most $n$.
An \textit{$n$-model} is a Kripke model based on
an $n$-frame.
Clearly, $\K_n$ is sound w.r.t.\ the class of all
$n$-frames.

We say that an irreflexive rooted $n$-frame
$\la W, R, r\ra$ is \textit{$k$-extensible} if
every $x\in W\setminus\{r\}$ is $R$-accessible
from the root $r$, and every set of nodes of height
at most $k-1$ has a tight predecessor in
$W\setminus\{r\}$.
In particular, the empty set must have a tight
predecessor distinct from the root.

In other words, a $k$-extensible $n$-frame can be
obtained by adjoining a new irreflexive root, which
has access to all other nodes, to a not necessarily
rooted $(n-1)$-frame containing all the required
tight predecessors.
The following lemma shows that the condition on the
root can always be satisfied when constructing
countermodels for $\K_n^\bx$.

\bl \label{lem:root-accessibility}
If $\K_n^\bx\nvdash\theta$, then there exists an
irreflexive $(n+1)$-model
$\cW=\la W, R, r, v\ra$ such that
$\cW, r \nVdash\theta$ and $rRx$ for every
$x\in W\setminus\{r\}$.
\el

\bp
We define the following conjunction of instances
of the transitivity schema:
\[
D_\theta:=
\bigwedge_{\bx\chi\in\mathrm{Sub}(\theta)}
\bigwedge_{1\leq j<n}
(\bx^j\chi\imp\bx^{j+1}\chi).
\]
Since $\K_n^\bx\vdash D_\theta$, we have
$\K_n^\bx\nvdash\theta$ only if
$\K_{n+1}\nvdash D_\theta\imp\theta$.

By the completeness theorem for $\K_{n+1}$, there
exists an $(n+1)$-tree $\cT=\la T, R, r, v\ra$
such that $\cT, r \Vdash D_\theta\land\neg\theta$.
We define an irreflexive $(n+1)$-model
$\cW=\la T, R', r, v\ra$ by putting
\[
R':=R\cup\{(r, x)\mid x\in T\setminus\{r\}\}.
\]
Notice that the generated submodels of all non-root
nodes remain unchanged and that the height of
the model does not increase.

Since $\cT, r \Vdash D_\theta$, for every
$\bx\chi\in\mathrm{Sub}(\theta)$ we have
\[
\cT, r \Vdash\bx\chi
\quad\text{iff}\quad
\cT, r \Vdash\bigwedge_{j=1}^{n}\bx^j\chi
\quad\text{iff}\quad
\cW, r \Vdash\bx\chi,
\]
where the last equivalence follows from the
construction of $R'$ and the boundedness of the
height of $\cT$.
Thus, by induction on the subformulas of $\theta$,
its truth value is preserved at the root.
In particular, $\cW, r \nVdash\theta$.
\ep

We are now ready to establish the completeness theorem
for $\K_n^\bx$.

\bt \label{th:comleteness-for-box}
A formula is derivable in $\K_n^\bx$ iff it is valid
at the root of every $n$-extensible irreflexive
$(n+1)$-frame.
\et

\bp
(\textit{Soundness}):
Clearly, all theorems of $\K_{n+1}$ are valid in
the class of $(n+1)$-frames, and
$\bx\phi\imp\bx\bx\phi$ is valid at the root of
any of our $(n+1)$-frames.
Suppose that
$\cW=\la W, R, r, v\ra$ is an $n$-extensible
irreflexive $(n+1)$-model such that
\[
\cW, r \nVdash
\bigvee_{i<k}\bx(\phi\land\bx^{n-1}\bot\imp\psi_i).
\]
Then, for each $i<k$, there exists a node $y_i\in W$
such that $rRy_i$ and
$\cW, y_i \nVdash\phi\land\bx^{n-1}\bot\imp\psi_i$;
i.e.\ $y_i$ is of height at most $n-1$,
$\cW, y_i \Vdash\phi$, and
$\cW, y_i \nVdash\psi_i$.
Since $\cW$ is $n$-extensible, there exists a tight
predecessor $x\in\cW$ of $\{y_i\mid i<k\}$.
It is easy to see that
$\cW, x \nVdash\bx\phi\imp\bigvee_{i<k}\bx\psi_i$.
By definition, $x\neq r$; therefore, $rRx$, whence
$\cW, r \nVdash
\bx(\bx\phi\imp\bigvee_{i<k}\bx\psi_i)$.

\medskip
\noindent
(\textit{Completeness}):
Suppose that $\K_n^\bx\nvdash\phi$.
We define
\[
B_\phi:=\mathrm{Sub}(\phi)\cup
\{\bx^j\bot\mid 0\leq j\leq n\}
\]
and let $R_\phi$ be the conjunction of all axioms
of $\K_n^\bx$ of the form
\[
\bx(\bx\bigwedge S\imp\bigvee\bx T)
\imp
\bigvee_{\psi\in T}
\bx(\bigwedge S\land\bx^{n-1}\bot\imp\psi),
\]
where $S, T\subseteq B_\phi$.

Since $\K_n^\bx\nvdash R_\phi\imp\phi$, by
Lemma~\ref{lem:root-accessibility}, there exists an
irreflexive $(n+1)$-model $\cW=\la W, R, r, v\ra$
such that $\cW, r \Vdash R_\phi\land\neg\phi$
and $rRx$ for every $x\in W\setminus\{r\}$.

\bl \label{lem:stage-in-extens}
Let $\cW=\la W, R, r, v\ra$ be an irreflexive
$(n+1)$-model such that
$\cW, r \Vdash R_\phi\land\neg\phi$ and $rRx$
for every $x\neq r$.
Then, for every set $Y\subseteq W\setminus\{r\}$
of nodes of height at most $n-1$, there exists an
irreflexive $(n+1)$-model $\cW'$ extending $\cW$
by a single node --- a tight predecessor of $Y$ ---
such that $\cW', r \Vdash R_\phi\land\neg\phi$
and the root $r$ has access to all non-root nodes
of $\cW'$.
\el

\bp
We consider the following partition of $B_\phi$:
\[
S:=\{\chi\in B_\phi\mid
\al{y\in Y}(\cW, y \Vdash\chi)\}
\quad\text{and}\quad
T:=\{\gd\in B_\phi\mid
\ex{y\in Y}(\cW, y \nVdash\gd)\}.
\]
By the construction of $S$ and $T$ and the assumption
on the heights of the nodes in $Y$, we have
\[
\cW, r \nVdash
\bigvee_{\psi\in T}
\bx(\bigwedge S\land\bx^{n-1}\bot\imp\psi).
\]
Since $\cW, r \Vdash R_\phi$, we obtain
\[
\cW, r \nVdash
\bx(\bx\bigwedge S\imp\bigvee\bx T),
\]
i.e.\ there exists a node $w\in W\setminus\{r\}$
such that
$\cW, w \Vdash
\bigwedge\bx S\land\bigwedge_{\psi\in T}\neg\bx\psi.$

We define an irreflexive $(n+1)$-model
$\cW'=\la W', R', r, v'\ra$ as follows:
\begin{itemize}
    \item $W':=W\cup\{x\}$, where $x\notin W$;
    \item $R':=R\cup\{(r, x)\}\cup
    \{(x, y)\mid y\in Y\}$;
    \item $v'$ agrees with $v$ at every node of $W$,
    and the valuation at $x$ coincides with that
    at $w$.
\end{itemize}
Clearly, $x$ is a tight predecessor of $Y$ of height
at most $n$, and the root has access to all non-root
nodes of $\cW'$.
By the construction of $\cW'$ and the choice of $w$,
for every $S'\subseteq B_\phi$ we have
\[
\cW', x \Vdash\bx\bigwedge S'
\quad\text{iff}\quad
S'\subseteq S
\quad\text{iff}\quad
\cW, w \Vdash\bx\bigwedge S'.
\]

Thus, by induction on $\chi$, we obtain
\[
\cW', x \Vdash\chi
\quad\text{iff}\quad
\cW, w \Vdash\chi
\]
for every Boolean combination $\chi$ of formulas
from $B_\phi$ and boxed conjunctions of such formulas.
Since $rRw$ and the generated submodels of all old
non-root nodes remain unchanged, the truth values
of formulas of the form $\bx\chi$, for such $\chi$,
coincide at the roots of $\cW$ and $\cW'$.
Hence, by a straightforward induction on the
subformulas of $R_\phi\land\neg\phi$, we obtain
$\cW', r \Vdash R_\phi\land\neg\phi$.
\ep

Returning to our initial model $\cW$, notice that
taking $S=\{\bot\}$ and $T=\varnothing$ in the
definition of $R_\phi$ yields the conjunct
$\neg\bx\neg\bx\bot$.
Since $\cW, r \Vdash R_\phi$, the empty set already
has a tight predecessor distinct from the root.

We put $\cW_1:=\cW$ and apply
Lemma~\ref{lem:stage-in-extens} successively.
At stage $k$, where $2\leq k\leq n$, we add, if needed,
tight predecessors for all non-empty sets $Y$ of
non-root nodes of $\cW_{k-1}$ such that
\[
\max\{h(y)\mid y\in Y\}=k-1,
\]
and denote the resulting model by $\cW_k$.

Observe that at every stage $k$, each newly added node
has height exactly $k$, and every stage requires only
finitely many applications of
Lemma~\ref{lem:stage-in-extens}.
Moreover, no new node of height at most $k$ is added
after stage $k$.
Consequently, after stage $n$, every set of non-root
nodes of height at most $n-1$ has a tight predecessor
distinct from the root.
Thus, $\cW_n$ is an $n$-extensible irreflexive
$(n+1)$-model, and by Lemma~\ref{lem:stage-in-extens},
we have $\cW_n, r \nVdash\phi$.
\ep

\subsection{\texorpdfstring{A basis of generalized $\K_n$-admissible rules}{}}

We are now ready to prove our main theorem, which
establishes that \eqref{eq:bases_n} forms a basis
of generalized $\K_n$-admissible rules.

\bt \label{th:adm-char}
Let $\Gamma$ and $\Delta$ be finite sets of formulas,
and let $\ol{p}$ be the list of all propositional
variables occurring in $\Gamma\cup\Delta$.
Then the following conditions are equivalent:
\benr
    \item $\Gamma\ad[\,\K_n]\!\Delta$;
    \item $\mathrm{AR}_n\vdash\Gamma\ar\Delta$;
    \item $\K_n^\bx\vdash
    \bigwedge\bx\Gamma\imp\bigvee\bx\Delta$;
    \item $\bigwedge\bx\Gamma\imp\bigvee\bx\Delta$
    is valid at the root of every $n$-extensible
    irreflexive $(n+1)$-frame;
    \item for every $\K_n$-projective formula
    $\pi\in\Fm(\ol{p})$, if $\pi\vdash_{\K_n}\phi$
    for all $\phi\in\Gamma$, then
    $\pi\vdash_{\K_n}\psi$ for some $\psi\in\Delta$.
\eenr
\et

\bp
We prove the theorem by establishing the following
cycle of implications:
\[
\text{(v)}\Imp\text{(iv)}\Imp\text{(iii)}
\Imp\text{(ii)}\Imp\text{(i)}\Imp\text{(v)}.
\]

$\text{(v)}\Imp\text{(iv)}$:
Let $\cW=\la W, R, r, v\ra$ be an $n$-extensible
irreflexive $(n+1)$-model such that
$\cW, r \Vdash\bx\phi$ for every $\phi\in\Gamma$.
We define the class
\[
M:=\{\cW_x\mid x\in W\setminus\{r\}\}
\]
and the following class of $n$-trees:
\[
M_{n-1}:=
\{\cT\in\mathrm{MOD}^n_{\ol{p}}\mid
\cT\sim_{n-1}\cW_x
\text{ for some }x\in W\setminus\{r\}\}.
\]
Notice that the observation in
Remark~\ref{rem2: bisimulation for trees} also holds
for arbitrary $n$-models, since its proof relies
only on the boundedness of height.
Consequently, $M_{n-1}$ is a stable class, and
$M_{n-1}\subseteq\mathrm{MOD}^n_{\ol{p}}(\phi)$
for every $\phi\in\Gamma$.

We now use the notion of $\leq_{n-1}$-closure
introduced in Section~\ref{sec5:finit-unif-in-Kn}.

\bl
$M_{n-1}$ is $\leq_{n-1}$-closed.
\el

\bp
Suppose that for some $n$-tree
$\cT=\la T, R', r', v'\ra$ we have
\[
\al{t\in T}\ex{\cU\in M_{n-1}}\ex{y\in\cU}
(\cT_t\sim_{n-1}\cU_y).
\]
In particular, $\cT_{r'}\sim_{n-1}\cU_y$ for some
$\cU\in M_{n-1}$ and $y\in\cU$.
Since $M_{n-1}$ is stable and closed under
$(n-1)$-bisimilarity, we obtain
$\cT=\cT_{r'}\in M_{n-1}$.
\ep

Therefore, by Proposition~\ref{prop1: <_k-closure},
$M_{n-1}=\mathrm{MOD}^n_{\ol{p}}(\pi)$ for some
formula $\pi\in\Fm(\ol{p})$ of modal depth at most
$n-1$.
The following lemma, together with
Theorem~\ref{theorem1: projectivity and ext},
shows that $\pi$ is $\K_n$-projective.

\bl
$M_{n-1}$ has the $\K_n$-extension property.
\el

\bp
Suppose that for some $n$-tree
$\cT=\la T, R', r', v'\ra$ we have
$\cT_t\in M_{n-1}$ for every $t\neq r'$.
For every $R'$-successor $t$ of $r'$, we choose
a node $x^t\in W\setminus\{r\}$ such that
$\cT_t\sim_{n-1}\cW_{x^t}$.
Since the height of every such $t$ is at most $n-1$,
the same bound holds for each $x^t$.
By $n$-extensibility, there exists a tight predecessor
$x\in W\setminus\{r\}$ of the set of all such nodes $x^t$.

We define a variant $\cT'$ of $\cT$ by assigning
to its root the valuation at $x$.
By the choice of $x$ and the nodes $x^t$, we have
$\cT'\sim_{n-1}\cW_x$, whence $\cT'\in M_{n-1}$.
\ep

As observed above, for every $\phi\in\Gamma$ we have
\[
\mathrm{MOD}^n_{\ol{p}}(\pi)=M_{n-1}
\subseteq\mathrm{MOD}^n_{\ol{p}}(\phi).
\]
The strong completeness theorem for $\K_n$
(Theorem~\ref{th:strong-completeness}) then yields
$\pi\vdash_{\K_n}\phi$ for every $\phi\in\Gamma$.
Applying assumption (v), we obtain some $\psi\in\Delta$
such that $\pi\vdash_{\K_n}\psi$, whence
\[
M_{n-1}=\mathrm{MOD}^n_{\ol{p}}(\pi)
\subseteq\mathrm{MOD}^n_{\ol{p}}(\psi).
\]

Notice that we cannot assert that $M\subseteq M_{n-1}$,
since the submodels generated by non-root nodes of
$n$-extensible models need not be trees (a node may
be reachable from their roots along several distinct
$R$-paths).
However, by the well-known unraveling construction
(see e.g.\ \cite[Proposition 2.15]{blackburn2001modal}),
for every $x\in W\setminus\{r\}$ we can construct an $n$-tree
$\cT_{r'}$ such that $\cW_x$ is a $p$-morphic image of
$\cT_{r'}$, whence, a fortiori, $\cW_x\sim_{n-1}\cT_{r'}$.
Notice that the unraveling construction preserves both finiteness and
height in our setting.
Since $\cT_{r'}\in M_{n-1}$, we have $\cT_{r'}\vDash\psi$,
and therefore $\cW, x\Vdash\psi$ for all $x\neq r$.
Thus, $\cW, r\Vdash\bx\psi$, which completes the proof.

\medskip
\noindent
$\text{(iv)}\Imp\text{(iii)}$:
This follows from Theorem~\ref{th:comleteness-for-box}.

\medskip
\noindent
$\text{(iii)}\Imp\text{(ii)}$:
This follows from Proposition~\ref{prop:boxed-logic}.

\medskip
\noindent
$\text{(ii)}\Imp\text{(i)}$:
It suffices to verify that every instance of
\eqref{eq:bases_n} is $\K_n$-admissible.
Suppose that for every $i<k$, we have
$\K_n\nvdash\phi\land\bx^{n-1}\bot\imp\psi_i$.
Then, for each $i<k$, there exists an $n$-tree
$\cT_i$ with root $r_i$ such that
$\cT_i, r_i \Vdash\phi\land\bx^{n-1}\bot$
and $\cT_i, r_i \nVdash\psi_i$.
Since $\cT_i, r_i \Vdash\bx^{n-1}\bot$,
each $\cT_i$ is an $(n-1)$-tree.
Therefore, we can take their sum
$\cT=\sum_{i<k}\cT_i$, which is an $n$-tree
with root $r$ such that
\[
\cT, r \nVdash\bx\phi\imp\bigvee_{i<k}\bx\psi_i.
\]

\medskip
\noindent
$\text{(i)}\Imp\text{(v)}$:
Suppose that for some $\K_n$-projective formula
$\pi\in\Fm(\ol{p})$ we have $\pi\vdash_{\K_n}\phi$
for every $\phi\in\Gamma$.
Let $\sigma$ be a $\K_n$-projective unifier of $\pi$.
Then $\sigma$ is also a $\K_n$-unifier of every
$\phi\in\Gamma$.
Since $\Gamma\ad[\,\K_n]\!\Delta$, there exists
some $\psi\in\Delta$ such that
$\K_n\vdash\sigma(\psi)$.
Recall that, by the projectivity condition, we have
\[
\pi\vdash_{\K_n}\sigma(\chi)\eqv\chi
\]
for every $\chi\in\Fm(\ol{p})$.
Hence, $\pi\vdash_{\K_n}\psi$, as desired.
\ep

\bcor \label{cor:dicide-rules}
The problem of generalized $\K_n$-admissibility
is decidable.
\ecor

\bp
The proof of Theorem~\ref{th:adm-char} shows that in
condition (v) it suffices to consider projective formulas
from the $\K_n$-projective approximation $\Pi^n_\phi$
of $\phi:=\bigwedge\Gamma$
(see Definition~\ref{proj_approx}).
Since $\Pi^n_\phi$ is effectively computable by
Theorem~\ref{th:n-approxim} and $\K_n$ is decidable,
the result follows.
\ep

\subsection{\texorpdfstring{Maximality with respect to admissibility}{}}

We now show that $\K_n$ is the only quasi-normal modal
logic admitting all generalized $\K_n$-admissible rules.
Recall that a modal logic $L$ is said to be
\textit{quasi-normal} if it is an extension of $\K$
closed under (MP) and (Sub).

\bt \label{th:maximality}
Let $L$ be a quasi-normal modal logic.
If all instances of \eqref{eq:bases_n} are $L$-admissible,
then $L\subseteq\K_n$.
\et

\bp
We adapt the argument of Je\v{r}\'abek
\cite[Theorem 5.4]{jevrabek2005admissible},
simplifying it by treating the propositional and modal
parts of characteristic formulas separately.
This allows us to apply the admissible rules directly
and use the substitution only afterwards.

For every $n$-tree $\cT$ over $\ol{p}$, we define
the characteristic formula $\chi_x$ of a node $x$
by induction on its height:
\[
\chi_x := \lambda_x\land\theta_x,
\]
where
\[
\lambda_x :=
\bigwedge_{x\Vdash p}p\land
\bigwedge_{x\nVdash p}\neg p,
\qquad
\theta_x :=
\bx\bigvee_{xRy}\chi_y\land
\bigwedge_{xRy}\dia\chi_y.
\]
As in Je\v{r}\'abek's proof, a straightforward induction
shows that $x\Vdash\chi_x$ and that, for every
$\psi\in\Fm(\ol{p})$, if $x\Vdash\psi$, then
$\K\vdash\chi_x\imp\psi$.

Suppose that $\K_n\nvdash\phi$.
By the completeness theorem for $\K_n$, there exists
an $n$-tree $\cT$ with root $r$ such that
$\cT, r\nVdash\phi$.
By the above property of characteristic formulas,
we have $\K\vdash\chi_r\imp\neg\phi$, whence
$L\vdash\phi\imp\neg\chi_r$.
It therefore suffices to show that every characteristic
formula is $L$-consistent.

We proceed by induction on the height of $x$.
First, we show that $\theta_x$ is $L$-consistent.
Otherwise, we would have
\[
L\vdash
\bx\bigvee_{xRy}\chi_y
\imp
\bigvee_{xRy}\bx\neg\chi_y.
\]
If $x$ is a leaf, this contradicts the admissibility
of the corresponding instance of \eqref{eq:bases_n}
with an empty conclusion ($L \nvdash \neg \bx \bot$).
Otherwise, by \eqref{eq:bases_n}, there exists
an $R$-successor $z$ of $x$ such that
\[
L\vdash
\left(\bigvee_{xRy}\chi_y\land\bx^{n-1}\bot\right)
\imp\neg\chi_z.
\]
Since $\chi_z$ is one of the disjuncts of
$\bigvee_{xRy}\chi_y$ and $h(z)\leq n-1$, we have
\[
\K\vdash
\chi_z\imp
\left(\bigvee_{xRy}\chi_y\land\bx^{n-1}\bot\right).
\]
Consequently, $L\vdash\neg\chi_z$, contradicting
the induction hypothesis.

It remains to show that $\chi_x$ is $L$-consistent.
Put $m:=h(x)$ and consider the substitution
\[
\sigma(p):=
\begin{cases}
\bx^{m-1}\bot\imp p, & \text{if } x\Vdash p;\\
\bx^{m-1}\bot\land p, & \text{otherwise}.
\end{cases}
\]
We claim that
\[
\K\vdash\theta_x\imp\sigma(\chi_x).
\]
Indeed, let $\cW$ be an arbitrary Kripke model and
$w$ a node such that $\cW, w\Vdash\theta_x$.
By the definition of $\theta_x$ and the properties
of the characteristic formulas $\chi_y$ for $xRy$,
we have
$\cW, w\Vdash\bx^m\bot\land\dia^{m-1}\top$.
Hence, $\bx^{m-1}\bot$ is false at $w$ and true
at every node reachable from $w$ by a path of positive
length. Thus, passing from $\cW$ to $\cW^\sigma$
assigns to $w$ the valuation specified by
$\lambda_x$ and preserves the valuation at all nodes
reachable from $w$ by such a path.
Consequently, $\cW^\sigma, w\Vdash\lambda_x\land\theta_x$,
i.e.\ $\cW^\sigma, w\Vdash\chi_x$.
By Proposition~\ref{prop:semantic-tool}, we have
$\cW, w\Vdash\sigma(\chi_x)$, and the claim follows
by the completeness of $\K$.

Now, if $L\vdash\neg\chi_x$, then
$L\vdash\neg\sigma(\chi_x)$ by closure under
substitutions, whence $L\vdash\neg\theta_x$,
contradicting the $L$-consistency of $\theta_x$.
This completes the induction.
\ep

\bcor \label{cor:admiss-rules-single}
The logic $\K_n$ is the only
quasi-normal modal logic admitting all generalized
$\K_n$-admissible rules.
\ecor

\bp
The inclusion $L\subseteq\K_n$ follows from
Theorem~\ref{th:maximality}, whereas the converse
inclusion follows from the admissibility in $L$
of the rules $\varnothing\ar\phi$ for all
$\phi\in\K_n$.
\ep

\section{Complexity analysis} \label{sec:complex-res}

In this section, we investigate the computational complexity
of $\K_n$-projectivity, $\K_n$-unifica-\\tion, and generalized
$\K_n$-admissibility, all of which have been shown to be
decidable in the preceding sections
(Corollaries~\ref{cor:decid-project},
\ref{cor:decid-in-Kn}, and~\ref{cor:dicide-rules}).
We establish the exact complexity of all three problems:
$\K_n$-projectivity is $\Pi^p_2$-complete,
$\K_n$-unification is $\mathrm{NP}$-complete,
and generalized $\K_n$-admissibility is
$\mathrm{coNEXP}$-complete for $n\geq 3$ and
$\Pi^p_3$-complete for $n=2$, the latter case
following from earlier results of Je\v{r}\'abek.
Moreover, we show that generalized $\K_n$-admissibility
belongs to $\mathrm{coNE}$.
As a first step, we determine the complexity of the
satisfiability problem for the logics $\K_n$.

\subsection{\texorpdfstring{Complexity of $\K_n$}{}}

Recall (see \cite[Def. 6.6]{blackburn2001modal}) that a logic
$L$ has \textit{the polysize model property w.r.t.\ a class
of Kripke models $M$} iff there exists a polynomial $p$
such that every $L$-consistent formula $\phi$ is satisfiable
in a model in $M$ containing at most $p(|\phi|)$ states.

\bpr \label{prop:polysize}
$\K_n$ has the polysize model property w.r.t.\
the class of all $n$-trees.
\epr

\bp
We show that every $\K_n$-satisfiable formula
$\phi\in\Fm(\ol{p})$ has a model with at most
$O(|\phi|^{n-1})$ nodes.
In this proof, we regard $\dia$ as the only primitive
modal connective and $\bx\psi$ as an abbreviation
for $\neg\dia\neg\psi$.

Assume that there exists an $n$-tree
$\cT=\la\ol{p}, T, R, v\ra$ with root $r$ such that
$\cT, r \Vdash\phi$.
Let $m$ denote the number of subformulas of $\phi$;
clearly, $m\leq|\phi|$.
We construct a submodel $\cT'\subseteq\cT$ by selecting
witnesses for diamond formulas.
Define sets $S_0, S_1, \ldots, S_{n-1}$ inductively
as follows.
Let $S_0=\{r\}$, and for each $0\leq d\leq n-2$,
each $x\in S_d$, and every $\dia\psi\in\mathrm{Sub}(\phi)$
such that $\cT, x \Vdash\dia\psi$, choose exactly one node
$y$ such that $xRy$ and $\cT, y \Vdash\psi$,
and add $y$ to $S_{d+1}$.

Let $T':=\bigcup_{d=0}^{n-1}S_d$ and define
$\cT':=\la\ol{p}, T', R', v'\ra$, where $R'$ and $v'$
are the restrictions of $R$ and $v$ to $T'$, respectively.
Clearly, $\cT'$ is an $n$-tree.
Since $|S_0|=1$ and each node generates at most $m$
successors in our construction, we have
$|S_d|\leq m^d$ for $1\leq d\leq n-1$.
Thus,
\[
|T'|\leq\sum_{d=0}^{n-1}m^d
=O(m^{n-1})=O(|\phi|^{n-1}),
\]
which is polynomial in $|\phi|$.

By induction on $\psi$, one can easily prove the following standard truth preservation
\bl 
$\cT', x \Vdash\psi$ iff $\cT, x \Vdash\psi$,
for every $x\in\cT'$ and every
$\psi\in\mathrm{Sub}(\phi)$.
\el
\noindent which completes the argument.
\ep 

\bt \label{th:NP-sat-prob}
The $\K_n$-satisfiability problem is $\mathrm{NP}$-complete.
\et

\bp
Membership in $\mathrm{NP}$ follows from
Proposition~\ref{prop:polysize}, since membership
in the class of $n$-trees and satisfaction of
a formula in a finite Kripke model can be checked
in polynomial time.
The $\mathrm{NP}$-hardness follows from the
$\mathrm{NP}$-completeness of classical
propositional satisfiability.
\ep

\subsection{\texorpdfstring{Complexity of $\K_n$-projectivity}{}}

We now establish the exact computational complexity
of $\K_n$-projectivity.
For background on the \textit{polynomial hierarchy},
we refer the reader to \cite{Arora_Barak_2009}. For related complexity lower bounds obtained by encoding
quantified Boolean formulas in modal unification with
parameters, see
\cite[Theorem 5.25]{jerabek2020rules}.

\bt \label{prop:proj-PSPACE}
For every fixed $n\geq 2$, the problem of deciding
whether a formula is $\K_n$-projective is
$\Pi^p_2$-complete.
\et

\bp
($\Pi^p_2$-membership):
We show that the complementary problem belongs
to $\Sigma^p_2$.
By Theorem~\ref{theorem1: projectivity and ext},
a formula $\phi\in\Fm(\ol{p})$ is not $\K_n$-projective
iff $\mathrm{MOD}^n_{\ol{p}}(\phi)$ fails to have the
$\K_n$-extension property.
Equivalently, there exists an $n$-tree
$\cT=\la T, R, r, v\ra$ over $\ol{p}$ such that
$\cT, x\Vdash\phi$ for every $x\neq r$, whereas
$\cT', r\nVdash\phi$ for every variant $\cT'$ of $\cT$.

Using the same construction as in
Proposition~\ref{prop:polysize}, we can bound the size
of such a tree by a polynomial in $|\phi|$.
Indeed, the construction preserves the truth values
of all subformulas of $\phi$ at the retained nodes.
Since changing the valuation at the root affects
neither the truth of modal subformulas at the root
nor the truth of formulas at non-root nodes,
the construction preserves the truth of $\phi$
under every valuation at the root.

Thus, to decide whether $\phi$ is not $\K_n$-projective,
it suffices to existentially choose an $n$-tree $\cT$
of polynomial size, verify that $\phi$ holds at every
non-root node, and universally choose a valuation
at the root to verify that $\phi$ fails there.
Since both verification steps can be performed in
polynomial time, the problem has the form
$\exists\cT\,\forall v'\,P(\cT, v')$, where $P$ is a
polynomial-time predicate and both quantified objects
are of polynomial size in $|\phi|$.
Hence, the problem of deciding whether a formula
is not $\K_n$-projective belongs to $\Sigma^p_2$.

\medskip
\noindent
($\Pi^p_2$-hardness):
We give a polynomial-time reduction from the
$\Pi^p_2$-complete problem of deciding the truth of
quantified Boolean formulas of the form
\[
\forall\ol{p}\exists\ol{q}\,F(\ol{p}, \ol{q}),
\]
where $F$ is a propositional formula and $\ol{p}$
and $\ol{q}$ are disjoint lists of variables.
We associate with each such formula the modal formula
\[
\phi_F:=\bx\bot\lor F(\bx\ol{p}, \ol{q}),
\]
where $F(\bx\ol{p}, \ol{q})$ is obtained from
$F(\ol{p}, \ol{q})$ by replacing each $p_i$ with
$\bx p_i$.
We claim that $\phi_F$ is $\K_n$-projective iff
$\forall\ol{p}\exists\ol{q}\,F(\ol{p}, \ol{q})$ is true.

Suppose first that the quantified Boolean formula
is true.
To establish the $\K_n$-extension property for
$\mathrm{MOD}^n_{\ol{p}, \ol{q}}(\phi_F)$, consider
an $n$-tree $\cT=\la T, R, r, v\ra$ such that
$\cT_x\vDash\phi_F$ for every $x\neq r$.
If $r$ is a leaf, then $\cT, r\Vdash\bx\bot$,
and hence $\cT\vDash\phi_F$.
Otherwise, the truth values of $\bx p_i$ at $r$
determine a Boolean assignment $a$ to $\ol{p}$.
By assumption, there exists a Boolean assignment $b$
to $\ol{q}$ such that $F(a, b)$ is true.
Since changing the valuation at the root does not
affect the truth values of $\bx p_i$ at $r$, assigning
$b$ to $\ol{q}$ at the root yields a variant $\cT'$
of $\cT$ such that
$\cT', r\Vdash F(\bx\ol{p}, \ol{q})$.
Consequently, $\cT'\vDash\phi_F$, which establishes
the extension property.

Conversely, suppose that the quantified Boolean
formula is false.
Then there exists a Boolean assignment $a$ to $\ol{p}$
such that $F(a, b)$ is false for every Boolean
assignment $b$ to $\ol{q}$.
Since $n\geq 2$, we can consider a two-node $n$-tree
$\cT$ with root $r$ and its unique successor $x$,
where the valuation of $\ol{p}$ at $x$ is given by $a$.
Clearly, $\cT_x\vDash\phi_F$, since
$\cT, x\Vdash\bx\bot$.
However, $\bx\bot$ is false at the root, and the
truth values of $\bx p_i$ at $r$ are determined by $a$.
By the choice of $a$, no variant of $\cT$ satisfies
$\phi_F$ at the root.
Thus, the extension property fails, and
Theorem~\ref{theorem1: projectivity and ext}
yields that $\phi_F$ is not $\K_n$-projective.

Since the construction of $\phi_F$ can be performed
in polynomial time, this establishes $\Pi^p_2$-hardness
and completes the proof.
\ep

Notice that the formulas constructed in the proof
of $\Pi^p_2$-hardness have modal depth at most $1$.
Thus, the problem remains $\Pi^p_2$-complete even
when restricted to formulas of modal depth at most $1$.

\subsection{\texorpdfstring{Complexity of $\K_n$-admissibility}{}}

We now turn to the computational complexity of ordinary
and generalized $\K_n$-admissibility.
The case $n=2$ is already covered by Je\v{r}\'abek's
results: since $\K_2=\mathsf{GL}+\bx^2\bot$, both
problems are $\Pi^p_3$-complete.
Our main concern here is the case $n\geq 3$, where
the logics $\K_n$ are no longer transitive.
We establish an upper bound for generalized admissibility
and a matching lower bound already for single-conclusion
rules.

Recall that
\[
\mathrm{NE}:=\bigcup_{c\geq 1}\mathrm{NTIME}(2^{cm}),
\qquad
\mathrm{NEXP}:=\bigcup_{c\geq 1}\mathrm{NTIME}(2^{m^c}),
\]
where $m$ denotes the input length, and that
$\mathrm{coNE}$ and $\mathrm{coNEXP}$ are their
respective complementary classes.
Although $\mathrm{coNE}\subsetneq\mathrm{coNEXP}$,
a $\mathrm{coNEXP}$-complete problem may belong to
$\mathrm{coNE}$, since the latter class is not closed
under polynomial-time reductions.
Thus, membership in $\mathrm{coNE}$ provides a sharper
upper bound than membership in $\mathrm{coNEXP}$.

Following the approach of Je\v{r}\'abek in
\cite[Theorem 5.2]{jevrabek2005admissible},
we establish the upper bound by making use of the
constructions employed in the completeness proof
for $\K_n^\bx$.

\bt \label{th:complexity-of-admissibility}
For every fixed $n\geq 2$, the set of generalized
$\K_n$-admissible rules is in $\mathrm{coNE}$.
\et

\bp
By Theorem~\ref{th:adm-char}, generalized
$\K_n$-admissibility is linear-time reducible to
derivability in $\K_n^\bx$.
It therefore suffices to show that
$\K_n^\bx\in\mathrm{coNE}$.

The proofs of Theorem~\ref{th:comleteness-for-box}
and Lemma~\ref{lem:root-accessibility} provide us
with the following reduction of $\K_n^\bx$ to
$\K_{n+1}$:
\[
\phi\mapsto
(R_\phi\land D_{(R_\phi\imp\phi)})\imp\phi.
\]
We show that this reduction can be computed in
time $2^{O(|\phi|)}$.

Since $n$ is fixed, we have $|B_\phi|=O(|\phi|)$.
Hence, $R_\phi$ consists of at most
$2^{2|B_\phi|}=2^{O(|\phi|)}$ conjuncts, each of
length polynomial in $|\phi|$.
Consequently, $R_\phi$ has length $2^{O(|\phi|)}$
and can be constructed within the same time bound.
Moreover, for any formula $\theta$, the length of
$D_\theta$ is $O(|\theta|^2)$, and its construction
takes polynomial time in $|\theta|$.
Thus, the entire reduction can be performed in
time $2^{O(|\phi|)}$, and the resulting formula
has length $2^{O(|\phi|)}$.

By Theorem~\ref{th:NP-sat-prob},
$\K_{n+1}\in\mathrm{coNP}$.
Therefore, non-derivability of the resulting formula
in $\K_{n+1}$ can be decided nondeterministically
in time polynomial in its length, i.e.\ in time
$2^{O(|\phi|)}$.
It follows that $\K_n^\bx\in\mathrm{coNE}$,
as desired.
\ep

We next establish a lower bound which, together with
Theorem~\ref{th:complexity-of-admissibility}, determines
the exact complexity of $\K_n$-admissibility for
$n\geq 3$.
Our proof is inspired by Je\v{r}\'abek's construction
in \cite[Theorem 3.2]{jerabek2007complexity}.
We simplify and adapt his argument to our setting by
employing dependency quantified Boolean formulas and
working directly with substitutions rather than with
extensible frames.

\bt \label{th:hardness-of-admissibility}
For every fixed $n\geq 3$, the problem of deciding
whether a single-conclusion rule is $\K_n$-admissible
is $\mathrm{coNEXP}$-hard.
\et

\bp
We give a polynomial-time reduction from the truth
problem for dependency quantified Boolean formulas
(DQBF), which is $\mathrm{NEXP}$-complete
\cite[Theorem 5.2.1]{peterson2001lower},
to $\K_n$-inadmissibility.

Recall that a dependency quantified Boolean formula
\[
\Phi :=
\forall p_1\ldots\forall p_m
\exists q_1(D_1)\ldots\exists q_k(D_k)
\,F(\ol{p}, \ol{q}),
\]
where $F$ is propositional and
$D_j\subseteq\{1,\ldots,m\}$ for every $j$, is true
iff there exist Boolean functions
$f_j:\{0,1\}^{D_j}\to\{0,1\}$, $1\leq j\leq k$,
such that
\[
F(a, f_1(a|_{D_1}),\ldots,f_k(a|_{D_k}))=1
\]
for every Boolean assignment $a$ to $\ol{p}$.

For each $1\leq i\leq m$, we put
\[
\ell_i :=
\bx\bot\land p_i\land
\bigwedge_{\substack{1\leq l\leq m\\l\neq i}}\neg p_l,
\qquad
A_i:=\dia\ell_i.
\]
Notice that the formulas $\ell_i$ are pairwise
inconsistent and can only be satisfied at leaves.
The formulas $A_i$ will be used to encode Boolean
assignments to $\ol{p}$.
To express the dependency of $q_j$ on the variables
indexed by $D_j$, we define
\[
C_j :=
\bigwedge_{i\in D_j}(\bx A_i\lor\bx\neg A_i)
\imp
(\bx q_j\lor\bx\neg q_j).
\]
Finally, we associate with $\Phi$ the formulas
\[
\alpha_\Phi :=
F(\ol{A}, \ol{q})\land\bigwedge_{j=1}^{k}C_j,
\qquad
\delta_\Phi :=
\neg\bigwedge_{i=1}^{m}A_i.
\]
We claim that $\Phi$ is true iff the rule
$\alpha_\Phi\ar\delta_\Phi$ is not $\K_n$-admissible.

Suppose first that $\Phi$ is true, and let
$f_1,\ldots,f_k$ be the corresponding Boolean functions.
For each $j$, let $G_j$ be a propositional formula
representing $f_j$.
We define a substitution $\sigma$ by putting
\[
\sigma(p_i):=p_i,
\qquad
\sigma(q_j):=G_j((A_i)_{i\in D_j}).
\]
By the choice of the functions $f_j$, the formula
$\sigma(F(\ol{A}, \ol{q}))$ is a substitution
instance of a propositional tautology.
Moreover, for each $j$, we have $\K\vdash\sigma(C_j)$,
since agreement among the successors of a node on the
truth values of all $A_i$ with $i\in D_j$ implies
agreement on the truth value of their Boolean
combination $G_j((A_i)_{i\in D_j})$.
Hence, $\K_n\vdash\sigma(\alpha_\Phi)$.

On the other hand, consider an $n$-tree of height at
most $2$ whose root has exactly $m$ successors
$x_1,\ldots,x_m$, with $x_i\Vdash\ell_i$ for every $i$.
Clearly, $\delta_\Phi$ is false at the root.
Since $\sigma(\delta_\Phi)=\delta_\Phi$, we obtain
$\K_n\nvdash\sigma(\delta_\Phi)$.
Thus, the rule $\alpha_\Phi\ar\delta_\Phi$
is not $\K_n$-admissible.

Conversely, suppose that there exists a substitution
$\sigma$ such that
\[
\K_n\vdash\sigma(\alpha_\Phi)
\quad\text{and}\quad
\K_n\nvdash\sigma(\delta_\Phi).
\]
By the completeness theorem for $\K_n$, there exists
an $n$-tree $\cT$ with root $r$ such that
$\cT, r\Vdash\sigma(A_i)$ for every $i$.
For each $i$, choose an $R$-successor $x_i$ of $r$
such that $\cT, x_i\Vdash\sigma(\ell_i)$.
Since the formulas $\sigma(\ell_i)$ are pairwise
inconsistent and contain $\bx\bot$ as a conjunct,
the nodes $x_i$ are pairwise distinct leaves.

For every Boolean assignment $a$ to $\ol{p}$,
we define a tree $\cT^a$ with root $r^a$ by taking
the sum of the generated submodels $\cT_{x_i}$
for which $a_i=1$, with an arbitrary valuation
at the new root.
By construction, $\cT^a$ has height at most $2$ and
\[
\cT^a, r^a\Vdash\sigma(A_i)
\quad\text{iff}\quad a_i=1.
\]
For each $j$, define $b_j(a)\in\{0,1\}$ by putting
$b_j(a)=1$ iff
$\cT^a, r^a\Vdash\sigma(q_j)$.
Since $\K_n\vdash\sigma(\alpha_\Phi)$, we have
\[
F(a, b_1(a),\ldots,b_k(a))=1
\]
for every Boolean assignment $a$ to $\ol{p}$.

It remains to show that $b_j(a)$ depends only on
$a|_{D_j}$.
Let $a$ and $a'$ be Boolean assignments such that
$a|_{D_j}=a'|_{D_j}$, and consider the sum of
disjoint copies of $\cT^a$ and $\cT^{a'}$,
with a new root $u$.
Since $n\geq 3$, $\cU$ is an $n$-tree.
By the choice of $a$ and $a'$, we have
\[
\cU, u\Vdash
\bigwedge_{i\in D_j}
(\bx\sigma(A_i)\lor\bx\neg\sigma(A_i)).
\]
Since $\K_n\vdash\sigma(C_j)$, it follows that
\[
\cU, u\Vdash
\bx\sigma(q_j)\lor\bx\neg\sigma(q_j).
\]
Consequently, $b_j(a)=b_j(a')$.

Thus, for each $j$, the function
$f_j:\{0,1\}^{D_j}\to\{0,1\}$ given by
$f_j(a|_{D_j}):=b_j(a)$ is well-defined, and
\[
F(a, f_1(a|_{D_1}),\ldots,f_k(a|_{D_k}))=1
\]
for every Boolean assignment $a$ to $\ol{p}$.
Hence, $\Phi$ is true.

Since the mapping
$\Phi\mapsto\alpha_\Phi\ar\delta_\Phi$
is computable in polynomial time, the result follows.
\ep

Combining the upper and lower bounds established above
with Je\v{r}\'abek's result for $\mathsf{GL}+\bx^2\bot$,
we obtain a complete classification of the computational
complexity of ordinary and generalized $\K_n$-admissibility.

\bt \label{th:admissibility-complexity-complete}
For every fixed $n\geq 2$, the problems of ordinary
and generalized $\K_n$-admissibi-\\lity are both
\benr
    \item $\Pi^p_3$-complete if $n=2$;
    \item $\mathrm{coNEXP}$-complete if $n\geq 3$.
\eenr
Moreover, both problems belong to $\mathrm{coNE}$
for every fixed $n\geq 2$.
\et

\bp
(i) follows from the equality
$\K_2=\mathsf{GL}+\bx^2\bot$ and
\cite[Propositions 2.7 and 3.15(ii)]{jerabek2007complexity}.
(ii) follows from
Theorems~\ref{th:complexity-of-admissibility}
and~\ref{th:hardness-of-admissibility}, since ordinary
admissibility is a special case of generalized
admissibility.
The last assertion follows directly from
Theorem~\ref{th:complexity-of-admissibility}.
\ep

\subsection{\texorpdfstring{Complexity of $\K_n$-unifiability}{}}

Finally, we turn to the computational complexity of
the unification problem.
In \cite[Open Questions 6 and 7]{balbiani2023remarks},
Balbiani et al.\ asked about the complexity of elementary
unification and unification with constants in the logics
$\K_n$, $\mathsf{Alt}_1+\bx^n\bot$, and other locally
tabular modal logics.
We settle these questions in the elementary setting
by establishing a more general result for normal modal
logics satisfying a finiteness condition weaker than
local tabularity.

Our argument generalizes that of Je\v{r}\'abek
\cite[Theorem 4.6]{jerabek2020rules}, who established
an $\mathrm{NP}$ upper bound for unification with
a fixed number of parameters in transitive modal
logics of bounded depth.

\bt \label{th:general-complexity-of-unification}
Let $L$ be a consistent normal modal logic in which
there are only finitely many ground formulas up to
provable equivalence.
Then the $L$-unification problem is $\mathrm{NP}$-complete.
\et

\bp
Recall that every $L$-unifiable formula has a ground
$L$-unifier.
By assumption, the Lindenbaum algebra $A_L$ of ground
formulas modulo provable equivalence in $L$ is finite.
Since $L$ is fixed, the size of $A_L$ is independent
of the input formula $\phi$.

A formula $\phi$ is therefore $L$-unifiable iff there
exists a valuation $v$ in $A_L$ such that $v(\phi)=1$.
To decide whether this is the case, it suffices to
nondeterministically assign an element of $A_L$ to each
variable occurring in $\phi$ and verify that the
resulting value of $\phi$ is $1$.
Since the operation tables of $A_L$ are fixed, each
algebraic operation takes constant time, and evaluating
$\phi$ recursively along its syntactic tree requires
at most $O(|\phi|)$ such operations.
Hence, the verification can be performed in polynomial
time, and the $L$-unification problem is in
$\mathrm{NP}$.

The $\mathrm{NP}$-hardness follows from the observation
that a propositional formula is $L$-unifiable iff
it is classically satisfiable.
Indeed, every $\mathsf{CL}$-unifier is also an
$L$-unifier.
Conversely, if $\phi$ is classically unsatisfiable,
then $\mathsf{CL}\vdash\neg\phi$, whence
$L\vdash\neg\sigma(\phi)$ for every substitution
$\sigma$.
By the consistency of $L$, no such substitution
can be an $L$-unifier of $\phi$.
\ep

Note that the result is non-uniform in $L$: the operation tables of $A_L$ are built into the
algorithm for each fixed logic $L$.
The theorem makes no claim about decidability when
a presentation of $L$ is itself part of the input.

Since local tabularity ensures that there are only
finitely many ground formulas up to provable
equivalence, we obtain the following corollary.

\bcor \label{cor:complexity-of-unification}
The unification problem for any consistent locally
tabular normal modal logic is $\mathrm{NP}$-complete.
In particular, this holds for $\K_n$ for every fixed
$n\geq 1$.
\ecor

The result holds irrespective of the unification type
of the logic. Thus, even the locally tabular logics
of nullary unification type exhibited by Dzik
et al.~\cite{dzik2022finitary}, namely those determined
by the frames $\mathfrak{F}_6$ and $\mathfrak{F}_{N5}$,
have $\mathrm{NP}$-complete unification problems.

Moreover, the result does not require the logic itself
to be decidable. For example, there exist recursively
axiomatizable undecidable normal extensions of
$\mathsf{K4}$ of depth $3$
(see \cite{zakharyaschev2001advanced}).
Being locally tabular, these logics have
$\mathrm{NP}$-complete elementary unification problems
despite the undecidability of their derivability problems.
\section{Concluding remarks and future research}
\label{sec9:future reseorch}

We conclude with a few observations concerning unification
and admissibility in the minimal modal logic $\K$,
whose unification type is known to be nullary
\cite{jevrabek2015blending}.
In view of the equality
\begin{equation}\label{eq:intersection-for-K}
    \K=\bigcap_{n\in\naturals}\K_n,
    \tag{$\ast$}
\end{equation}
one might expect that $\K$-unifiability could be
characterized in terms of $\K_n$-unifiability.
However, the formula $\phi:=p\eqv\neg\bx p$ provides
a counterexample: it is not $\K$-unifiable, since it
is not satisfiable on a one-point reflexive frame,
but it is $\K_n$-unifiable for every $n\geq 1$.
Indeed, putting $\chi_0:=\bot$ and
$\chi_{n+1}:=\neg\bx\chi_n$, one readily obtains
$\K_n\vdash\chi_{n-1}\eqv\chi_n$ by induction on $n$,
using Lemma~\ref{lem:modal properties-for-K}~(ii).
Thus, the substitution $p\mapsto\chi_{n-1}$ is a
$\K_n$-unifier of $\phi$.
The author arrived at this example after reading
E.~Je\v{r}\'abek's reply to a question posed by
S.~Desarzens on MathOverflow%
\footnote{\url{https://mathoverflow.net/q/442159}}
(see also \cite{desarzens2023one} for related results).

Nevertheless, by \eqref{eq:intersection-for-K} and
the inclusions $\K_{n+1}\subseteq\K_n$, a fixed
substitution $\sigma$ is a $\K$-unifier of a formula
$\phi$ iff it is a $\K_n$-unifier of $\phi$ for
infinitely many $n$.
Since generalized rules have finitely many conclusions,
it follows that any generalized rule which is
$\K_n$-admissible for infinitely many $n$ is also
$\K$-admissible.
The converse, however, fails even for single-conclusion
rules: the rule $\bx p/p$ is $\K$-admissible but is
not $\K_n$-admissible for any $n\geq 1$.
These observations illustrate the limitations of
approximating unification and admissibility in $\K$
by those in the logics $\K_n$.

Finally, two natural directions for further research
are suggested by our results:
\ben
    \item Construct independent bases of generalized
    $\K_n$-admissible rules, along the lines of
    Je\v{r}\'abek's work
    \cite{jerabek2008independent} on transitive
    modal logics.

    \item Construct explicit bases of ordinary
    (single-conclusion) $\K_n$-admissible rules.
\een

We expect that the methods developed in this paper,
combined with the techniques of Je\v{r}\'abek
\cite{jevrabek2005admissible,jerabek2008independent},
can be used to address both tasks.
To keep the paper within reasonable bounds,
we leave these questions for further investigation.
\section{Acknowledgments}

I would like to thank my research advisors
Lev~D.~Beklemishev and Mojtaba~Mojtahedi for their
careful reading of the manuscript and valuable discussions.

The main results of this paper were presented in a short talk
at the 16th International Conference on Advances in Modal
Logic (AiML~2026) in Amsterdam; see \cite{lukashov2026aiml}
for the extended abstract.

The author used ChatGPT 6.2 (OpenAI) to assist with
the revision of the manuscript, including the
clarification and refinement of its arguments.

\bibliographystyle{plain}
\bibliography{ref}
\end{document}